\documentclass[11pt]{amsart}
\usepackage[margin=1in]{geometry}
\usepackage{amsmath,amssymb,amsthm,mathtools}
\usepackage{enumitem}
\usepackage{booktabs}
\usepackage{array}
\usepackage{tikz}
\usepackage{cite}
\usepackage{hyperref}
\hypersetup{colorlinks=true, linkcolor=blue, citecolor=blue, urlcolor=blue}

\newtheorem{theorem}{Theorem}[section]
\newtheorem{proposition}[theorem]{Proposition}
\newtheorem{lemma}[theorem]{Lemma}
\newtheorem{corollary}[theorem]{Corollary}
\newtheorem{mainthm}{Theorem}

\theoremstyle{definition}
\newtheorem{definition}[theorem]{Definition}
\newtheorem{remark}[theorem]{Remark}

\DeclareMathOperator{\sech}{sech}
\DeclareMathOperator{\tr}{tr}
\DeclareMathOperator{\re}{Re}
\DeclareMathOperator{\artanh}{artanh}
\newcommand{\D}{\mathbb D}
\newcommand{\C}{\mathbb C}
\newcommand{\R}{\mathbb R}
\newcommand{\id}{\mathrm{id}}

\title[Semigroup reparametrizations of weighted integral operators]{Semigroup reparametrizations of a class of weighted integral operators}
\author{Epameinondas A. Diamantopoulos}
\address{Department of Electrical and Computer Engineering, Democritus University of Thrace, Xanthi, Greece}
\date{}

\begin{document}

\begin{abstract}
We study a class of integral operators that includes the Ces\`aro operator, its adjoint, the reduced Hilbert matrix operator and the Hilbert matrix operator. The operators that we consider can be represented as averages of weighted composition operators induced by M\"obius maps. We show that these maps can be reparametrized as a semigroup if and only if their family contains the identity; for the weighted composition operators, up to constant factors, the numerator and denominator of the inducing map in this representation must in addition have no nonconstant common factor. So the Hilbert matrix operator admits no such reparametrization, whereas the other three operators do.

We classify all operators with this property on the space of bounded holomorphic functions, and we write each of them as an average, with an explicit density, of a group of weighted composition operators. Three families arise: averages over the real line of the group of the reduced Hilbert matrix operator; resolvents, up to constant factors, of explicit weighted composition semigroups, among them the Ces\`aro operator; and averages over affine maps, among them the adjoint of the Ces\`aro operator.
\end{abstract}

\maketitle

\section{Introduction}\label{sec:intro}
In this article, we study the integral operator
\begin{equation}\label{eq:I}
I(f)(z)=\frac{1}{v(z)-u(z)}\int_{u(z)}^{v(z)}\frac{f(\zeta)}{K(\zeta, z)}\,d\zeta,\qquad K(\zeta, z) = A(\zeta)z+B(\zeta),
\end{equation}
where $A$, $B$, $u$ and $v$ are affine functions with real coefficients and $u\not\equiv v$. We assume that $u$ and $v$ map $\D$ into $\overline\D$. The integral is taken along the segment $[u(z),v(z)]$. With $\zeta=r_z(t)$, where $r_z(t)=(1-t)\,u(z)+t\,v(z)$, it becomes
\begin{equation}\label{eq:I-param}
I(f)(z)=\int_0^1\frac{f(r_z(t))}{K(r_z(t),z)}\,dt .
\end{equation}
For $z\in\D$ the point $r_z(t)$ lies in $\D$ for $0<t<1$ (Section~\ref{sec:prelim}). We call $I$ \emph{well-posed} if the kernel does not vanish on the segment of integration:
\begin{equation}\label{eq:W}
K(r_z(t),z)\ne0\qquad\text{for every } z\in\D \text{ and } 0\le t\le1 .
\end{equation}
Then, for every bounded holomorphic function $f$ on $\D$, the integral in \eqref{eq:I-param} converges for every $z\in\D$, and the function $I(f)$ defined by it is holomorphic on $\D$.

This class was introduced in \cite{Diamantopoulos2010} as a generalization of several classical operators, including the Ces\`aro operator $\mathcal C$ \cite{Cowen1984,Siskakis1986,Siskakis1987,Siskakis1996}, its adjoint $\mathcal A$, the reduced Hilbert matrix operator $H_0$ and the Hilbert matrix operator $\mathcal H$ \cite{DiamantopoulosSiskakis2000}. Table~\ref{tab:examples} lists them, together with a fifth operator, $\mathcal J$, studied in \cite{Siskakis1986,Diamantopoulos2010}. 

If $I$ is well-posed, then, at every point $z\in\D$ with $u(z)\ne v(z)$ and $\gamma_t(z)\in\D$ for $0<t<1$, the change of variable $\zeta=\gamma_t(z)$ gives the representation (Lemma~\ref{lem:average-derivation})
\begin{equation}\label{eq:average}
I(f)(z)=\int_0^1T_t(f)(z)\,dt,\qquad T_t(f)(z)=w_t(z)\,f(\gamma_t(z)).
\end{equation}
Here $\gamma_t=N_t/D_t$ is the map that will be defined formally in Section~\ref{sec:prelim} as a weighted mean of $u(z)$ and $v(z)$, and $w_t=1/D_t$. In all the specific cases so far in the literature, $\gamma_t$ has the following properties:
\begin{enumerate}[label=\textup{(C\arabic*)}]
\item $\gamma_t$ is a M\"obius function of $t$ for fixed $z$, with no pole in $[0,1]$.
\item $\gamma_0=u$ and $\gamma_1=v$.
\item The weight is $w_t=1/D_t$, where $D_t$ is the denominator of $\gamma_t=N_t/D_t$.
\item $\gamma_t$ is a M\"obius function of $z$ for fixed $t$, after canceling the common factor $g(z)$ of $N_t$ and $D_t$.
\item $\gamma_t$ is not constant for $0<t<1$.
\end{enumerate}

For example, for the Ces\`aro operator $\mathcal C(f)(z)=\frac1z\int_0^z\frac{f(\zeta)}{1-\zeta}\,d\zeta$ the change of variable is $\gamma_t(z)=tz/(1-(1-t)z)$, and
\[
\mathcal C(f)(z)=\int_0^1\frac{1}{1-(1-t)z}\,f\Bigl(\frac{tz}{1-(1-t)z}\Bigr)\,dt.
\]

The Hilbert matrix operator $\mathcal H(f)(z)=\int_0^1\frac{f(\zeta)}{1-\zeta z}\,d\zeta$ and the reduced Hilbert matrix operator $H_0(f)(z)=\frac12\int_{-1}^1\frac{f(\zeta)}{1-\zeta z}\,d\zeta$ have representations of the same form, with $\gamma_t(z)=t/(1-(1-t)z)$ and $\gamma_t(z)=(z+2t-1)/((2t-1)z+1)$, respectively.

Despite this common form, the families $\{T_t\}$ behave differently. For $\mathcal C$ we have $\gamma_s\circ\gamma_t=\gamma_{st}$ and $w_t(z)\,w_s(\gamma_t(z))=w_{st}(z)$, so $t=e^{-r}$ turns $\{T_t\}$ into a one-parameter semigroup. For the reduced Hilbert matrix operator $H_0$, the substitution $2t-1=\tanh r$ turns the maps $\gamma_t$ into the group $z\mapsto(z+\tanh r)/(1+z\tanh r)$ and, after multiplication by the scalar $1/\cosh r$, the operators $T_t$ into a group. For $\mathcal H$, on the other hand, no reparametrization turns the maps $\gamma_t$ into a semigroup (Corollary~\ref{cor:hilbert}), although the maps of $\mathcal C$ and $\mathcal H$ differ only in the numerator. 

When, after a change of parameter and multiplication by constants, $\{T_t\}$ is a semigroup, $I$ can be expressed through its generator and semigroup methods become available \cite{Cowen1984,Siskakis1986,Siskakis1987,Siskakis1996}. Since this is a crucial property, a natural question emerges concerning the conditions that imply it:
\begin{center}
\emph{Given an operator of the form \eqref{eq:I}, when does a reparametrization exist that turns its M\"obius maps $\gamma_t$, or, up to constant factors, the corresponding operators $T_t$, into a one-parameter semigroup?}
\end{center}

We answer this question for operators whose maps $\gamma_t$ satisfy (C1)--(C4), as in all the specific cases that have been studied in the literature. It turns out that a semigroup of maps need not give a semigroup of operators, because of the common factor $g$ of $N_t$ and $D_t$. Our first result is:

\begin{mainthm}[Theorems~\ref{thm:reparam} and~\ref{thm:lift}]\label{mainthm:A}
Let $\gamma_t=N_t/D_t$ satisfy (C1)--(C4), let $T_tf=\frac{1}{D_t}\cdot f\circ\gamma_t$, and let $g$ be the common factor of $N_t$ and $D_t$, which does not depend on $t$. Then:
\begin{enumerate}[label=\textup{(\roman*)}]
\item The maps $\gamma_t$, $0\le t\le1$, can be reparametrized as a semigroup if and only if they contain the identity, that is, if $\gamma_\tau(z)=z$ for all $z$, for some $\tau\in[0,1]$.
\item The operators $T_t$, after a change of parameter and multiplication by constants, form a semigroup if and only if the maps $\gamma_t$ contain the identity and $g$ is constant.
\end{enumerate}
\end{mainthm}

The reparametrization in Theorem~\ref{mainthm:A} is local: it covers the maps $\gamma_t$ for $t$ in a subinterval of $[0,1]$ that starts at $\tau$, and it cannot pass through a constant map (Section~\ref{sec:orbits}). For the operators of Theorem~\ref{mainthm:B} below, all the maps $\gamma_t$, $0<t<1$, belong to one group (Theorem~\ref{thm:unified}).

Hereafter, we say that $I$ is \emph{of semigroup type} if the corresponding operators $T_t$ can be turned into a semigroup, after a change of parameter and multiplication by constants. By Theorem~\ref{mainthm:A}, these are exactly the operators whose maps $\gamma_t$ contain the identity and for which $g$ is constant; such an operator is determined by its maps, up to a constant factor (Section~\ref{sec:lift-criterion}). Our second result describes these operators.

\begin{mainthm}[Theorems~\ref{thm:configurations}, \ref{thm:main-classification} and~\ref{thm:unified}]\label{mainthm:B}
Let $I$ be of semigroup type, with maps $\gamma_t$ that satisfy (C1)--(C5).
\begin{enumerate}[label=\textup{(\alph*)}]
\item The endpoints $u$ and $v$ occur in exactly three configurations (Theorem~\ref{thm:configurations}), which lead to three explicit families of kernels $K(\zeta,z)$ (Theorem~\ref{thm:main-classification}).
\item $I$ is an integral $\frac1g\int_\Omega\varrho(r)\,U_r\,dr$, over an interval $\Omega$ and with an explicit density $\varrho$, of a group $\{U_r\}$ of weighted composition operators $U_rf=(\varphi_r')^{1/2}\,(f\circ\varphi_r)$, where $\{\varphi_r\}$ is a one-parameter group of real M\"obius maps (Theorem~\ref{thm:unified}).
\end{enumerate}
\end{mainthm}

Up to constant factors, the well-posed members of these three families are a one-parameter family $\mathcal P_b$, which contains the reduced Hilbert matrix operator; a two-parameter family $\mathcal O_{a,r_2}$, which contains $\mathcal C$ and $\mathcal J$; and a family $\mathcal R_u$ of averages over affine maps, which contains $\mathcal A$ (Section~\ref{sec:lifted} and Table~\ref{tab:classification}). For them, the interval $\Omega$ of Theorem~\ref{mainthm:B}(b) is $\R$, a half-line and, unless $u$ is constant, a bounded interval, respectively; and, up to a constant factor, $\mathcal O_{a,r_2}$ is a resolvent of the generator of its semigroup, $\mathcal R_u$ is one exactly when $u$ is constant, and $\mathcal P_b$ never is. Up to constant factors and real M\"obius changes of variable, every $\mathcal O_{a,r_2}$ is $\mathcal C$, $\mathcal A$, $\mathcal J$ or $\mathcal O_{0,r}$ (Corollary~\ref{cor:covariance-classes}), and $\mathcal J$ is, up to sign, a resolvent of the generator of the group of $H_0$ (Remark~\ref{rem:same-group}).

Theorems~\ref{mainthm:A} and~\ref{mainthm:B} are algebraic: they concern the M\"obius maps $\gamma_t$ and their matrices, and they require neither that $\gamma_t$ map $\D$ into $\D$ nor that $I$ be well-posed; until Section~\ref{sec:lifted} we only assume that the denominators $D_t$ of Section~\ref{sec:prelim} do not vanish identically \eqref{eq:standing}. Throughout, $f$ ranges over $H^\infty(\D)$; $T_tf(z)=w_t(z)\,f(\gamma_t(z))$ is defined at the points $z\in\D$ with $\gamma_t(z)\in\D$, and identities between such expressions, such as the semigroup law of Theorem~\ref{mainthm:A}(ii), are meant at the points where both sides are defined. The operators $T_t$ act on functions on $\D$, and \eqref{eq:average} holds at every point of $\D$ with $u(z)\ne v(z)$, only when the maps $\gamma_t$, $0<t<1$, send $\D$ into $\D$. This holds for all the well-posed operators of semigroup type (Remark~\ref{rem:selfmaps-coverage}), and we assume it only in Lemma~\ref{lem:average-derivation}, at the point $z$ considered.

Part~\ref{part:semigroup} (Sections~\ref{sec:identity}--\ref{sec:lift-criterion}) proves Theorem~\ref{mainthm:A}, and Part~\ref{part:classification} (Sections~\ref{sec:configurations}--\ref{sec:lifted}) proves Theorem~\ref{mainthm:B} and describes the well-posed operators of the three families. Section~\ref{sec:conclusion} contains open problems.

\emph{Formal verification.} The algebraic computations of this article have been checked with the proof assistant Lean~4 \cite{deMouraUllrich2021} and its library Mathlib \cite{Mathlib2020}; the code is available at \cite{LeanCompanion}. The checked statements include the matrix identities of Section~\ref{sec:identity}, the change of variable of Section~\ref{sec:prelim}, the case analysis in Theorems~\ref{thm:configurations} and~\ref{thm:main-classification}, and the matrices of the three families and their M\"obius covariance (Section~\ref{sec:lifted}). The analytic and geometric arguments, such as integrals, limits and the position of the maps relative to $\D$, are not formalized. Each formal statement refers to the result that it checks, and the documentation of the code lists the numbered results that have no formal counterpart.

\part{The maps and the operators as a semigroup}\label{part:semigroup}

\section{M\"obius maps and matrices}\label{sec:identity}

Let $\widehat\C=\C\cup\{\infty\}$ and $\widehat\R=\R\cup\{\infty\}$. To a $2\times2$ matrix $N=\begin{psmallmatrix}a&b\\c&d\end{psmallmatrix}$ we associate the map $\gamma_N$ of $\widehat\C$ defined by
\[
\gamma_N(z)=\frac{az+b}{cz+d}.
\]
If $\det(N)\ne0$, then $\gamma_N$ is a nonconstant M\"obius map, while if $\det(N)=0$ and $N\ne0$, then $\gamma_N$ is a constant map; for $N=0$ the quotient is $0/0$ for every $z$, so $\gamma_N$ is not defined. We write $I$ for the identity matrix, which the context distinguishes from the operator $I$ of \eqref{eq:I}. For invertible $M$ and $N$, $\gamma_M=\gamma_N$ if and only if $M$ is a constant multiple of $N$, and $\gamma_{MN}=\gamma_M\circ\gamma_N$ (see e.g. \cite{Beardon1983}). Moreover,
\[
\gamma_N'(z)=\frac{\det N}{(cz+d)^2}.
\]

\subsection*{Fixed points and eigenvectors}
Let $N\ne0$ with $(c,d)\ne(0,0)$, and let $Q_N(z)=cz^2+(d-a)z-b$. Then
\begin{equation}\label{eq:mobius-fixed}
\gamma_N(z)=z-\frac{Q_N(z)}{cz+d}.
\end{equation}
Here $Q_N\equiv0$ exactly when $N$ is a multiple of $I$, that is, when $\gamma_N=\id$, and $Q_N$ depends linearly on $N$. We regard $Q_N$ as a polynomial of degree two on $\widehat\C$ and count its zeros with multiplicity: $\infty$ is a zero exactly when $c=0$, with multiplicity $2-\deg Q_N$, so that a polynomial $Q_N\not\equiv0$ has exactly two zeros in $\widehat\C$. If $\det N\ne0$ and $\gamma_N\ne\id$, then the fixed points of $\gamma_N$ in $\widehat\C$ are exactly the zeros of $Q_N$ (see, e.g., \cite[Chapter~3]{Needham1997}); if $\det N=0$, then $\gamma_N$ is constant, although $Q_N$ may have two distinct zeros. If $N$ is real and not a multiple of $I$, then the zeros of $Q_N$ are of one of the following kinds.
\begin{enumerate}[label=\textup{(\alph*)}]
\item Two distinct zeros $p,q\in\C$, real or complex conjugate: $c\ne0$ and $Q_N(z)=c(z-p)(z-q)$.
\item A real zero $p$ and the zero $q=\infty$: $c=0$, $d\ne a$ and $Q_N(z)=(d-a)(z-p)$.
\item A double real zero $p$: $c\ne0$ and $Q_N(z)=c(z-p)^2$.
\item A double zero at $\infty$: $c=0$, $d=a$ and $Q_N=-b\ne0$.
\end{enumerate}
Since $N\begin{psmallmatrix}\zeta\\1\end{psmallmatrix}=\begin{psmallmatrix}a\zeta+b\\c\zeta+d\end{psmallmatrix}$ and $Q_N(\zeta)=\zeta(c\zeta+d)-(a\zeta+b)$, a point $\zeta\in\C$ is a zero of $Q_N$ exactly when $\begin{psmallmatrix}\zeta\\1\end{psmallmatrix}$, the \emph{vector of $\zeta$}, is an eigenvector of $N$, with eigenvalue $\lambda_\zeta=c\zeta+d$; similarly, $\infty$ is a zero exactly when $\begin{psmallmatrix}1\\0\end{psmallmatrix}$, the \emph{vector of $\infty$}, is an eigenvector, with eigenvalue $\lambda_\infty=a$. If $Q_N\not\equiv0$ has the zeros $p$ and $q$, with $q=\infty$ if one of them is $\infty$, then $\lambda_p$ and $\lambda_q$ are the eigenvalues of $N$, counted with multiplicity: if $p\ne q$, the vectors of $p$ and $q$ form a basis of eigenvectors, and if $p=q$, the vector of $p$ is the only eigenvector, up to a constant factor, so that $\lambda_p$ is a double eigenvalue. In particular, $\det N=\lambda_p\lambda_q$.

\subsection*{\texorpdfstring{The operators $\Lambda_N$}{The operators Lambda}}
By (C3), the weight of the operator $T_t$ in \eqref{eq:average} is the reciprocal of the denominator of its map. Accordingly, for a matrix $N=\begin{psmallmatrix}a&b\\c&d\end{psmallmatrix}$ with $(c,d)\ne(0,0)$ and a function $f$ holomorphic on $\D$, we write
\[
\Lambda_Nf(z)=\frac{1}{cz+d}\cdot f(\gamma_N(z))
\]
at every point $z\in\D$ with $cz+d\ne0$ and $\gamma_N(z)\in\D$. Unlike the map $\gamma_N$, this operator depends on the matrix $N$ itself: $\Lambda_{\kappa N}=\kappa^{-1}\Lambda_N$ for every constant $\kappa\ne0$.

\begin{lemma}[Products of the operators $\Lambda_N$]\label{lem:Lambda}
\begin{enumerate}[label=\textup{(\roman*)}]
\item Let $M$ and $N$ be invertible $2\times2$ matrices. Then $\Lambda_N(\Lambda_Mf)=\Lambda_{MN}f$, wherever both sides are defined.
\item Let $X$ be a $2\times2$ matrix. Then, for all $r,s\in\R$, we have $\Lambda_{e^{rX}}(\Lambda_{e^{sX}}f)=\Lambda_{e^{(r+s)X}}f$, wherever both sides are defined, and
\[
\frac{\partial}{\partial r}\Lambda_{e^{rX}}f\Big|_{r=0}=-Q_Xf'-(x_{21}z+x_{22})f ,
\]
where $(x_{21},x_{22})$ is the bottom row of $X$.
\end{enumerate}
\end{lemma}

\begin{proof}
(i) Let $(c',d')$ be the bottom row of $M$. By definition,
\[
\Lambda_N(\Lambda_Mf)(z)=\frac{1}{cz+d}\cdot(\Lambda_Mf)(\gamma_N(z))=\frac{1}{(cz+d)\bigl(c'\gamma_N(z)+d'\bigr)}\cdot f\bigl(\gamma_M(\gamma_N(z))\bigr) .
\]
Here $\gamma_M\circ\gamma_N=\gamma_{MN}$. Moreover, $N\begin{psmallmatrix}z\\1\end{psmallmatrix}=(cz+d)\begin{psmallmatrix}\gamma_N(z)\\1\end{psmallmatrix}$, so the denominator is the second coordinate of $MN\begin{psmallmatrix}z\\1\end{psmallmatrix}$, that is, the denominator of $\Lambda_{MN}f(z)$.

(ii) Since $e^{sX}e^{rX}=e^{(r+s)X}$, the first claim follows from (i). For the second, note that $e^{rX}=I$ and $\partial_re^{rX}=X$ at $r=0$. So the numerator and the denominator of $\gamma_{e^{rX}}(z)$ are $z$ and $1$ at $r=0$, and their derivatives there are $x_{11}z+x_{12}$ and $x_{21}z+x_{22}$. Hence
\[
\frac{\partial}{\partial r}\gamma_{e^{rX}}(z)\Big|_{r=0}=(x_{11}z+x_{12})-z\,(x_{21}z+x_{22})=-Q_X(z),
\]
and differentiating the quotient of $f(\gamma_{e^{rX}}(z))$ by this denominator gives the formula.
\end{proof}

\subsection*{Maps that are M\"obius in a parameter}
Let $\gamma_t(z)$ be M\"obius as a function of $t$, with $\gamma_0(z)=u(z)$ and $\gamma_1(z)=v(z)$. Then $\gamma_t(z)=N_t(z)/D_t(z)$, where $N_t(z)$ and $D_t(z)$ are affine in $t$. Since $N_0(z)=u(z)D_0(z)$ and $N_1(z)=v(z)D_1(z)$, we have $N_t(z)=(1-t)u(z)D_0(z)+tv(z)D_1(z)$ and $D_t(z)=(1-t)D_0(z)+tD_1(z)$, so that
\[
\gamma_t(z)=\frac{\bigl(v(z)D_1(z)-u(z)D_0(z)\bigr)t+u(z)D_0(z)}{\bigl(D_1(z)-D_0(z)\bigr)t+D_0(z)}.
\]

If, in addition, $\gamma_t(z)$ is M\"obius as a function of $z$, then, for some functions $a_0,a_1,b_0,b_1$ of $t$, there is a second, equivalent expression
\[
\gamma_t(z)=\frac{a_1(t)z+a_0(t)}{b_1(t)z+b_0(t)}.
\]
The $2\times2$ matrices that correspond to the M\"obius structure of $\gamma_t(z)$ as a function of $t$ and as a function of $z$ are, respectively,
\[
P(z)=\begin{pmatrix}v(z)D_1(z)-u(z)D_0(z)&u(z)D_0(z)\\D_1(z)-D_0(z)&D_0(z)\end{pmatrix},\qquad M(t)=\begin{pmatrix}a_1(t)&a_0(t)\\b_1(t)&b_0(t)\end{pmatrix}.
\]
Furthermore,
\begin{equation}\label{eq:detP}
\det P(z)=\bigl(v(z)-u(z)\bigr)D_0(z)D_1(z),\qquad \partial_t\gamma_t(z)=\frac{\det P(z)}{D_t(z)^2}.
\end{equation}
If $\det P(z)\ne0$, then $\gamma_t(z)$ is a nonconstant M\"obius function of $t$; so it takes each value of $\widehat\C$ for at most one $t$, and its values for $t\in\widehat\R$ form a circle or a line. We use $P(z)$ for the change of variable in Section~\ref{sec:prelim}, and $M(t)$ for the fixed points and the semigroup reparametrizations in Section~\ref{sec:orbits}.

\section{The change of variable}\label{sec:prelim}

Throughout, all functions are holomorphic on $\D$. Let $A_i,B_i,x_i,\lambda_i$, $i=1,2$, be real numbers, and let
\[
A(\zeta)=A_1\zeta+A_2,\qquad B(\zeta)=B_1\zeta+B_2,\qquad u(z)=x_1+\lambda_1z,\qquad v(z)=x_2+\lambda_2z .
\]
We assume $|x_i|+|\lambda_i|\le1$, a condition equivalent to the fact that $u$ and $v$ map $\D$ into $\overline\D$. For $z\in\D$ we have $|u(z)|<1$, unless $u$ is the constant $1$ or $-1$, and likewise for $v$; since $u\not\equiv v$, the points $u(z)$ and $v(z)$ are not the same point of the unit circle, so $r_z(t)=(1-t)\,u(z)+t\,v(z)$ lies in $\D$ for $0<t<1$. Since interchanging $u$ and $v$ leaves $I$ unchanged, we label the endpoints so that $v=\id$ if one of them is the identity, and $u<v$ if both are constant, as in Table~\ref{tab:examples}. Let also $K_u(z)=K(u(z),z)$ and $K_v(z)=K(v(z),z)$.

In this section, we show that the map $\gamma_t$ and its weight are uniquely determined by the properties (C1)--(C3). Indeed, for a fixed $z$, by (C1) and (C2), $\gamma_t(z)$ is a M\"obius function of $t$ with $\gamma_0(z)=u(z)$ and $\gamma_1(z)=v(z)$. So, as in Section~\ref{sec:identity}, $\gamma_t(z)=N_t(z)/D_t(z)$, where $N_t(z)$ and $D_t(z)$ are affine in $t$ and are determined by $\gamma_t$ only up to a common factor depending on $z$. We show that (C3) fixes this factor.

By \eqref{eq:detP}, the substitution $\zeta=\gamma_t(z)$ has $d\zeta=\bigl(v(z)-u(z)\bigr)D_0(z)D_1(z)\,D_t(z)^{-2}\,dt$, so that
\[
\frac{d\zeta}{\bigl(v(z)-u(z)\bigr)K(\zeta,z)}=\frac1{D_t(z)}\,\frac{D_0(z)D_1(z)}{D_t(z)K(\gamma_t(z),z)}\,dt .
\]
So the weight is $1/D_t$, as (C3) requires, exactly when the second fraction on the right equals $1$, that is, when $D_t(z)K(\gamma_t(z),z)=D_0(z)D_1(z)$ for every $t$. Since $K$ is affine in $\zeta$, the left side of this equation is $(A_1z+B_1)N_t(z)+(A_2z+B_2)D_t(z)$, which is affine in $t$; so it suffices to compare the two sides at $t=0$ and $t=1$, where the left side is $D_0K_u$ and $D_1K_v$. Hence the equation holds exactly when $D_0=K_v$ and $D_1=K_u$, that is, when
\begin{equation}\label{eq:D}
D_t(z)=K\bigl((1-t)v(z)+tu(z),z\bigr)=(1-t)K_v(z)+tK_u(z),\qquad t\in\R .
\end{equation}
Then $\det P(z)=(v(z)-u(z))K_u(z)K_v(z)$ and $D_t(z)K(\gamma_t(z),z)=K_u(z)K_v(z)$ for every $t$. Thus (C3) fixes the common factor of $N_t$ and $D_t$, and ties $D_t$ to the kernel $K$.

We assume that
\begin{equation}\label{eq:standing}
D_t\not\equiv0\qquad\text{for every } t\in[0,1].
\end{equation}
This holds whenever $I$ is well-posed: since $(1-t)\,v(z)+t\,u(z)=r_z(1-t)$, condition \eqref{eq:W} says that $D_t(z)\ne0$ for every $z\in\D$ and $t\in[0,1]$. In particular, $K_v=D_0$ and $K_u=D_1$ are not identically zero; since also $u\not\equiv v$, we have $\det P(z)\ne0$ for all but finitely many $z$. For such $z$, $\gamma_t(z)$ is a nonconstant M\"obius function of $t$; so it takes each value of $\widehat\C$ for at most one $t$. The next lemma collects these facts: the map $\gamma_t=N_t/D_t$ satisfies (C1)--(C3), and the change of variable $\zeta=\gamma_t(z)$ gives the representation \eqref{eq:average}.

\begin{lemma}[The change of variable]\label{lem:average-derivation}
For $t\in\R$ let $N_t(z)=(1-t)K_v(z)\,u(z)+tK_u(z)\,v(z)$ and $D_t(z)=(1-t)K_v(z)+tK_u(z)$, and for $t\in[0,1]$ let
\begin{equation}\label{eq:gamma-ND}
\gamma_t(z)=\frac{N_t(z)}{D_t(z)} .
\end{equation}
Let $z\in\D$, with $(v(z)-u(z))\,K_u(z)\,K_v(z)\ne0$ and $\gamma_t(z)\in\D$ for $0<t<1$. Then $\gamma_t$ satisfies (C1)--(C3) at $z$, and, for every $f\in H^\infty(\D)$,
\begin{equation}\label{eq:lemma-identity}
\frac1{v(z)-u(z)}\int_{u(z)}^{v(z)}\frac{f(\zeta)}{K(\zeta,z)}\,d\zeta=\int_0^1\frac{1}{D_t(z)}\cdot f(\gamma_t(z))\,dt ,
\end{equation}
that is, \eqref{eq:average} holds at $z$.
\end{lemma}

\begin{proof}
By the computation above, $\det P(z)=(v(z)-u(z))K_u(z)K_v(z)\ne0$; so $\gamma_t(z)$ is a nonconstant M\"obius function of $t$, with $\gamma_0(z)=u(z)$ and $\gamma_1(z)=v(z)$. It has no pole in $[0,1]$, since $D_0(z)D_1(z)=K_v(z)K_u(z)\ne0$ and a pole $t\in(0,1)$ would give $\gamma_t(z)=\infty\notin\D$. This gives (C1), (C2), and (C3), and the same computation turns the substitution $\zeta=\gamma_t(z)$ into \eqref{eq:lemma-identity}, but with the integral taken along the path $\Gamma_z=\{\gamma_t(z):0\le t\le1\}$.

It remains to replace $\Gamma_z$ by the segment $[u(z),v(z)]$. The path $\Gamma_z$ is an arc of the circle or line $\{\gamma_t(z):t\in\widehat\R\}$, and it lies in $\overline\D$; let $\mathcal D_z\subseteq\overline\D$ be the closed region bounded by $\Gamma_z$ and $[u(z),v(z)]$. The function $K(\cdot,z)$ is affine, and a direct computation shows that its only zero, if there is one, is the point $\gamma_\infty(z)=-(A_2z+B_2)/(A_1z+B_1)$, the image of $t=\infty$. This point lies on the same circle or line but, since $t\mapsto\gamma_t(z)$ is injective, not on $\Gamma_z$; hence it does not lie in $\mathcal D_z$. Now let $f\in H^\infty(\D)$ and $0<s<1$. The function $f(s\zeta)/K(\zeta,z)$ is holomorphic in a neighborhood of $\mathcal D_z$; so, by Cauchy's theorem, its integrals along $\Gamma_z$ and along $[u(z),v(z)]$ coincide. Letting $s\to1$, by dominated convergence, gives \eqref{eq:lemma-identity}.
\end{proof}

\begin{table}[t]
\footnotesize
\setlength{\tabcolsep}{4pt}
\begin{tabular}{lcccc}
\toprule
Operator & $(A_1,A_2,B_1,B_2)$ & $(x_1,\lambda_1;\,x_2,\lambda_2)$ & $M(t)$ & $\tau$\\
\midrule
Ces\`aro $\mathcal C(f)(z)=\frac1z\int_0^z\frac{f(\zeta)}{1-\zeta}\,d\zeta$ & $(0,0,-1,1)$ & $(0,0;\,0,1)$ & $\begin{psmallmatrix}t&0\\t-1&1\end{psmallmatrix}$ & $1$\\[6pt]
Adjoint $\mathcal A(f)(z)=\frac1{z-1}\int_1^zf(\zeta)\,d\zeta$ & $(0,0,0,1)$ & $(1,0;\,0,1)$ & $\begin{psmallmatrix}t&1-t\\0&1\end{psmallmatrix}$ & $1$\\[6pt]
$\mathcal J(f)(z)=\frac1{z-1}\int_1^z\frac{f(\zeta)}{-1-\zeta}\,d\zeta$ & $(0,0,-1,-1)$ & $(1,0;\,0,1)$ & $\begin{psmallmatrix}-(t+1)&t-1\\t-1&-(t+1)\end{psmallmatrix}$ & $1$\\[6pt]
Reduced Hilbert $H_0(f)(z)=\frac12\int_{-1}^1\frac{f(\zeta)}{1-\zeta z}\,d\zeta$ & $(-1,0,0,1)$ & $(-1,0;\,1,0)$ & $\begin{psmallmatrix}1&2t-1\\2t-1&1\end{psmallmatrix}$ & $\tfrac12$\\[6pt]
Hilbert matrix $\mathcal H(f)(z)=\int_0^1\frac{f(\zeta)}{1-\zeta z}\,d\zeta$ & $(-1,0,0,1)$ & $(0,0;\,1,0)$ & $\begin{psmallmatrix}0&t\\t-1&1\end{psmallmatrix}$ & none\\
\bottomrule
\end{tabular}
\caption{The five classical operators of \cite{Diamantopoulos2010} in the form \eqref{eq:I}: parameters, the matrix $M(t)$ with bottom row $D_t$, and the value $\tau$ with $\gamma_\tau=\id$.}
\label{tab:examples}
\end{table}

In the rest of this section we regard $\gamma_t$ as a function of $z$: we cancel the common factor of $N_t$ and $D_t$, introduce the matrix $M(t)$ of the resulting M\"obius maps, and normalize its coefficients when the family contains the identity.

\subsection*{\texorpdfstring{The common factor $g$}{The common factor g}}
Under (C1)--(C3), the numerator $N_t$ and the denominator $D_t$ of $\gamma_t$ are polynomials in $z$, of degree at most $3$ and $2$, and they may have a common factor that does not depend on $t$. Since $D_0=K_v$ and $D_1=K_u$, every factor common to $N_t$ and $D_t$ for every $t$ divides $K_u$ and $K_v$. Conversely, every common factor of $K_u$ and $K_v$ divides $N_t$ and $D_t$ for every $t$. Hence the greatest factor common to $N_t$ and $D_t$ for every $t$ is
\[
g(z)=\gcd(K_u,K_v),
\]
determined up to a constant factor; since $K_u$ and $K_v$ have real coefficients, we choose $g$ with real coefficients. We write $N_t=g\,\widehat N_t$ and $D_t=g\,\widehat D_t$, so that $\gamma_t=\widehat N_t/\widehat D_t$.

\subsection*{Operators with the same maps}
To see how the maps $\gamma_t$ depend on the kernel, we locate $\gamma_t(z)$ on the line through $u(z)$ and $v(z)$ by the ratio $(\gamma_t-u)/(v-\gamma_t)$. By \eqref{eq:gamma-ND}, $\gamma_t-u=tK_u(v-u)/D_t$ and $v-\gamma_t=(1-t)K_v(v-u)/D_t$; in the quotient, the factors $D_t$ and $v-u$ cancel, and
\begin{equation}\label{eq:ratio}
\frac{\gamma_t(z)-u(z)}{v(z)-\gamma_t(z)}=\frac{t\,K_u(z)}{(1-t)\,K_v(z)},\qquad 0<t<1 .
\end{equation}
So the maps $\gamma_t$ depend on the kernel only through the ratio $K_u/K_v$, and they determine it; and $K$, being affine in $\zeta$, is determined by $K_u$ and $K_v$. Hence two operators of the form \eqref{eq:I} have the same maps if and only if they have the same endpoints and their kernels differ by a factor $h(z)$ that does not depend on $\zeta$; then $D_t$ is multiplied by $h$, and $T_t$ and $I$ are divided by $h$. Thus, having the same maps is an equivalence relation, and the class of $I$ consists of the operators $I/h$, with common factor $hg$, up to a constant factor.

\subsection*{\texorpdfstring{The matrix $M(t)$}{The matrix M(t)}}
From now on we assume (C4), that is, that after canceling $g$, each $\gamma_t$ is a M\"obius map of $z$:
\begin{equation}\label{eq:gamma-mobius}
\gamma_t(z)=\frac{a_1(t)z+a_0(t)}{b_1(t)z+b_0(t)},\qquad
w_t(z)=\frac1{D_t(z)}=\frac1{g(z)\,\widehat D_t(z)},\qquad \widehat D_t(z)=b_1(t)z+b_0(t),
\end{equation}
where $a_0,a_1,b_0,b_1$ are affine functions of $t$. This holds for all the classical examples (Table~\ref{tab:examples}). Since $N_t$, $D_t$ and $g$ have real coefficients, so do $a_0,a_1,b_0,b_1$. So the matrix $M(t)$ of $\gamma_t$ (Section~\ref{sec:identity}) is real, affine in $t$ and well defined for every $t\in\R$; it is the main tool of Section~\ref{sec:orbits}. For $t\in\R\setminus[0,1]$ we let $\gamma_t=\gamma_{M(t)}$; here $M(t)\ne0$, since otherwise $M(s)=(s-t)\bigl(M(1)-M(0)\bigr)$ for every $s$, and then $\gamma_0=\gamma_1$. These maps do not enter the representation \eqref{eq:average}, and they need not map $\D$ into itself.

In the notation of Section~\ref{sec:identity}, \eqref{eq:gamma-mobius} says that
\begin{equation}\label{eq:T-Lambda}
T_t=\frac1g\,\Lambda_{M(t)} .
\end{equation}
So $I$ is, up to the factor $1/g$, the average of the operators $\Lambda_N$ over the segment of matrices $M(t)$, $0\le t\le1$.

\subsection*{Normalization}
We say that the family $\{\gamma_t\}_{0\le t\le1}$ \emph{contains the identity} if $\gamma_\tau(z)=z$ for every $z\in\D$, for some $\tau\in[0,1]$. Then $\widehat N_\tau=z\widehat D_\tau$, and comparing coefficients gives
\[
a_0(\tau)=b_1(\tau)=0,\qquad a_1(\tau)=b_0(\tau)=k ,
\]
that is, $M(\tau)=kI$; here $k\ne0$, because $\widehat D_\tau\not\equiv0$. Dividing all four coefficients by $k$ leaves the maps $\gamma_t$ unchanged; it replaces $\widehat D_t$ by $k^{-1}\widehat D_t$ and $g$ by $kg$, so that $D_t=g\widehat D_t$ and the weight $w_t$ are unchanged. We therefore \emph{normalize} the coefficients by $a_1(\tau)=b_0(\tau)=1$, that is, by $M(\tau)=I$.

For the five classical operators of \cite{Diamantopoulos2010} (Table~\ref{tab:examples}) we have $g=1$, and the matrix $M(t)$ shown in the table is the one whose bottom row is $D_t$. Four of these families contain the identity, and their matrices are normalized, except for $\mathcal J$, where $M(1)=-2I$.

\section{\texorpdfstring{The maps $\gamma_t$ as a semigroup}{The maps as a semigroup}}\label{sec:orbits}

Throughout the remainder of the article, we assume \eqref{eq:standing}, $\gamma_t$ as in \eqref{eq:gamma-mobius}, and the conditions $|x_i|+|\lambda_i|\le1$ and $u\not\equiv v$. In this section we show that the maps $\gamma_t$ can be reparametrized as a semigroup exactly when the family $\{\gamma_t\}$ contains the identity (Theorem~\ref{thm:reparam}). We then describe all the maps of such a family through their common fixed points (Lemma~\ref{lem:orbit-structure}).

\begin{definition}[Semigroup reparametrization]\label{def:admits-reparam}
The family $\{\gamma_t\}$ can be \emph{reparametrized as a semigroup} if there are $r_0>0$ and a continuous, nonconstant function $\rho\colon[0,r_0)\to[0,1]$ such that the maps $\psi_r=\gamma_{\rho(r)}$ satisfy
\[
\psi_r\circ\psi_s=\psi_{r+s}\quad\text{whenever } r,\ s,\ r+s\in[0,r_0).
\]
\end{definition}

This definition is local: it concerns the maps $\gamma_t$ with $t=\rho(r)$, $0\le r<r_0$, which need not be all the maps of the family. Theorem~\ref{thm:reparam} says when such a reparametrization exists, and the remark after its proof how far it can extend.

Suppose that the family contains the identity, $\gamma_\tau=\id$, so that $M(\tau)=I$ (Section~\ref{sec:prelim}). Since $M$ is affine in $t$, its derivative $\dot M=dM/dt$ is a constant real matrix, and $M(t)=I+(t-\tau)\dot M$. We write $\delta=t-\tau$ and $\dot M=\begin{psmallmatrix}\dot a_1&\dot a_0\\\dot b_1&\dot b_0\end{psmallmatrix}$, so that
\begin{equation}\label{eq:normalization}
\begin{aligned}
a_1(t)&=1+\delta\dot a_1, & a_0(t)&=\delta\dot a_0,\\
b_1(t)&=\delta\dot b_1, & b_0(t)&=1+\delta\dot b_0.
\end{aligned}
\end{equation}
Since $Q_N$ depends linearly on $N$ and $Q_I=0$, we have $Q_{M(t)}=\delta Q$, where $Q=Q_{\dot M}$, that is, $Q(z)=\dot b_1z^2+(\dot b_0-\dot a_1)z-\dot a_0$; so, by \eqref{eq:mobius-fixed},
\begin{equation}\label{eq:gamma-Q}
\gamma_t(z)=z-\frac{\delta\,Q(z)}{\widehat D_t(z)}\qquad(\widehat D_t\not\equiv0).
\end{equation}
We also write $\widehat D_t=1+\delta L$, where $L(z)=\dot b_1z+\dot b_0$. Since $\gamma_0=u\not\equiv v=\gamma_1$, the polynomial $Q$ is not identically zero, that is, $\dot M$ is not a multiple of $I$. Hence, by \eqref{eq:gamma-Q}, $\gamma_t=\id$ only for $\delta=0$, that is, $t=\tau$.

\begin{theorem}[When the maps form a semigroup]\label{thm:reparam}
The family $\{\gamma_t\}$ can be reparametrized as a semigroup if and only if it contains the identity.
\end{theorem}

\begin{proof}
Let the family be reparametrized as a semigroup $\{\psi_r\}$. Then $\psi_0\circ\psi_0=\psi_0$ (take $r=s=0$). By \eqref{eq:standing}, $M(\rho(0))\ne0$, so the map $\psi_0=\gamma_{\rho(0)}$ is either an invertible M\"obius map or a constant. In the first case, $\psi_0\circ\psi_0=\psi_0$ gives $\psi_0=\id$, so the family contains the identity. In the second case, $\psi_0$ is a constant $\kappa$, and then $\psi_s=\psi_0\circ\psi_s\equiv\kappa$ for every $s\in[0,r_0)$, that is, $\gamma_t\equiv\kappa$ for every $t\in\rho([0,r_0))$. Since $\rho$ is continuous and nonconstant, this set is infinite, which contradicts the observation after \eqref{eq:standing}. So only the first case occurs.

Conversely, let $\gamma_\tau=\id$, so that $M(t)=I+(t-\tau)\dot M$, where $\dot M$ is not a multiple of $I$. By the Cayley--Hamilton theorem, $\dot M^2=(\tr\dot M)\,\dot M-(\det\dot M)\,I$; so all the powers of $\dot M$, and hence $e^{r\dot M}$, lie in the span of $I$ and $\dot M$. Since $I$ and $\dot M$ are linearly independent, $e^{r\dot M}=\nu(r)I+\xi(r)\dot M$ for unique real numbers $\nu(r)$ and $\xi(r)$, which depend differentiably on $r$, because $e^{r\dot M}$ does. Since $e^{r\dot M}=I+r\dot M+O(r^2)$, we have $\nu(0)=1$, $\xi(0)=0$ and $\xi'(0)=1$. So, for $r$ near $0$, we have $\nu(r)\ne0$ and
\[
e^{r\dot M}=\nu(r)\,M\bigl(\tau+\xi(r)/\nu(r)\bigr) .
\]
Here the parameter $\tau+\xi(r)/\nu(r)$ equals $\tau$ at $r=0$ and increases with $r$ near $0$. To keep it in $[0,1]$, we let $r$ increase if $\tau<1$ and decrease if $\tau=1$: let $\varepsilon=1$ if $\tau<1$, let $\varepsilon=-1$ if $\tau=1$, and let
\[
\rho(r)=\tau+\frac{\xi(\varepsilon r)}{\nu(\varepsilon r)} .
\]
Then $\rho$ is differentiable near $0$, with $\rho(0)=\tau$ and $\rho'(0)=\varepsilon$. So there is $r_0>0$ such that $\rho$ is continuous and not constant on $[0,r_0)$ and, for $0\le r<r_0$, we have $\nu(\varepsilon r)\ne0$, $\rho(r)\in[0,1]$ and
\begin{equation}\label{eq:exp-M}
e^{\varepsilon r\dot M}=\nu(\varepsilon r)\,M(\rho(r)) .
\end{equation}
Thus $\psi_r=\gamma_{\rho(r)}$ is the map of the matrix $e^{\varepsilon r\dot M}$. Since $e^{\varepsilon(r+s)\dot M}=e^{\varepsilon r\dot M}e^{\varepsilon s\dot M}$ and $\gamma_{AB}=\gamma_A\circ\gamma_B$, it follows that $\psi_r\circ\psi_s=\psi_{r+s}$ whenever $r,s,r+s\in[0,r_0)$.
\end{proof}

The reparametrization is local, and it cannot pass through a constant map. Indeed, each map $\gamma_t$ is an invertible M\"obius map or a constant (Section~\ref{sec:identity}); if $r_1>0$ were the smallest parameter with $\psi_{r_1}$ constant, then $\psi_{r_1}=\psi_{r_1/2}\circ\psi_{r_1/2}$ would be invertible. For example, for $K\equiv1$, $u(z)=-z/2$ and $v=\id$ we have $\gamma_t(z)=(3t-1)z/2$ and $\tau=1$; since $\gamma_{1/3}\equiv0$, no reparametrization as a semigroup reaches the maps with $t\le\frac13$. For the operators of semigroup type whose maps satisfy (C5), on the other hand, all the maps $\gamma_t$, $0<t<1$, belong to one group of M\"obius maps (Theorem~\ref{thm:unified}).

\begin{corollary}[The Hilbert matrix operator]\label{cor:hilbert}
The maps $\gamma_t$ of the Hilbert matrix operator $\mathcal H$ cannot be reparametrized as a semigroup.
\end{corollary}

\begin{proof}
By Theorem~\ref{thm:reparam}, it suffices to show that the family does not contain the identity. Its matrix $M_{\mathcal H}(t)=\begin{psmallmatrix}0&t\\t-1&1\end{psmallmatrix}$ (Table~\ref{tab:examples}) has the diagonal entries $0$ and $1$ for every $t$, so it is never a multiple of $I$.
\end{proof}

\subsection*{Projections and normal forms}
In the rest of this section we describe the maps $\gamma_t$ of a family that contains the identity. This shows the geometric content of the theorem. We first derive two normal forms of a map $\gamma_N$, in terms of its fixed points.

Let $p\ne q$ be points of $\widehat\C$, with $p\in\C$. Let $E_p$ be the matrix that fixes the vector of $p$ and annihilates the vector of $q$, and let $E_q$ be defined in the same way, with $p$ and $q$ interchanged. Explicitly,
\[
E_p=\frac1{p-q}\begin{pmatrix}p&-pq\\1&-q\end{pmatrix},\qquad E_q=\frac1{q-p}\begin{pmatrix}q&-pq\\1&-p\end{pmatrix}\qquad(q\in\C),
\]
and $E_p=\begin{psmallmatrix}0&p\\0&1\end{psmallmatrix}$, $E_\infty=\begin{psmallmatrix}1&-p\\0&0\end{psmallmatrix}$ if $q=\infty$. We call $E_p$ and $E_q$ the \emph{projections of the pair $(p,q)$}. They satisfy $E_p+E_q=I$ and $E_pE_q=E_qE_p=0$, and $\gamma_{E_p}\equiv p$, $\gamma_{E_q}\equiv q$. If the vectors of $p$ and $q$ are eigenvectors of a matrix $N$, with eigenvalues $\lambda_p$ and $\lambda_q$, then
\begin{equation}\label{eq:spectral}
N=\lambda_pE_p+\lambda_qE_q ,
\end{equation}
since both sides act in the same way on these two vectors. Such matrices are multiplied coordinatewise: the product of $\lambda_pE_p+\lambda_qE_q$ and $\lambda_p'E_p+\lambda_q'E_q$ is $\lambda_p\lambda_p'E_p+\lambda_q\lambda_q'E_q$. In particular, $e^{\lambda_pE_p+\lambda_qE_q}=e^{\lambda_p}E_p+e^{\lambda_q}E_q$.

The representation \eqref{eq:spectral}, and its analogue for a double zero, give the normal forms of $\gamma_N$. Let $Q_N\not\equiv0$ have the zeros $p$ and $q$, with $q=\infty$ if one of them is $\infty$, and let $\lambda_p$ and $\lambda_q$ be the corresponding eigenvalues of $N$ (Section~\ref{sec:identity}).
\begin{enumerate}[label=\textup{(N\arabic*)}]
\item\label{N1} Let $p\ne q$. If $q\in\C$, applying \eqref{eq:spectral} to the vector of $z$ gives
\[
N\begin{pmatrix}z\\1\end{pmatrix}=\frac{\lambda_p(z-q)}{p-q}\begin{pmatrix}p\\1\end{pmatrix}-\frac{\lambda_q(z-p)}{p-q}\begin{pmatrix}q\\1\end{pmatrix},
\]
and therefore
\[
\gamma_N(z)-p=\frac{\lambda_q\,(z-p)}{cz+d},\qquad \gamma_N(z)-q=\frac{\lambda_p\,(z-q)}{cz+d}.
\]
So $\gamma_N\equiv p$ if $\lambda_q=0$, and $\gamma_N\equiv q$ if $\lambda_p=0$. Otherwise, dividing the two relations gives
\[
W(\gamma_N(z))=\frac{\lambda_q}{\lambda_p}\,W(z),\qquad\text{where } W(z)=\frac{z-p}{z-q}.
\]
If $q=\infty$, then $N\begin{psmallmatrix}z\\1\end{psmallmatrix}=\lambda_p\begin{psmallmatrix}p\\1\end{psmallmatrix}+\lambda_q(z-p)\begin{psmallmatrix}1\\0\end{psmallmatrix}$. So $\gamma_N\equiv p$ if $\lambda_q=0$, $\gamma_N\equiv\infty$ if $\lambda_p=0$, and otherwise $\gamma_N(z)-p=\frac{\lambda_q}{\lambda_p}(z-p)$, which is the same relation with $W(z)=z-p$.
\item\label{N2} Let $p=q\in\C$. Since $\lambda_p$ is a double eigenvalue, $(N-\lambda_pI)^2=0$, by the Cayley--Hamilton theorem, and $N\ne\lambda_pI$; so the image of $N-\lambda_pI$ lies in its kernel, and both are spanned by the vector of $p$. Comparing the second coordinates, we get $(N-\lambda_pI)\begin{psmallmatrix}z\\1\end{psmallmatrix}=c(z-p)\begin{psmallmatrix}p\\1\end{psmallmatrix}$, hence $\gamma_N(z)-p=\lambda_p(z-p)/\bigl(\lambda_p+c(z-p)\bigr)$. So $\gamma_N\equiv p$ if $\lambda_p=0$, and otherwise
\[
\frac1{\gamma_N(z)-p}=\frac1{z-p}+\frac c{\lambda_p}.
\]
If $p=q=\infty$, then $c=0$ and $d=a=\lambda_\infty$; so $\gamma_N(z)=z+\dfrac bd$, or $\gamma_N\equiv\infty$ if $\lambda_\infty=0$.
\end{enumerate}

\subsection*{The form of the maps}
Let again $\gamma_\tau=\id$. The polynomial $Q$ has two zeros in $\widehat\C$, counted with multiplicity. For $t\ne\tau$ they are the zeros of $Q_{M(t)}=\delta Q$; so they correspond to the common eigenvectors of $\dot M$ and of all the matrices $M(t)$, and they are the common fixed points of the invertible maps $\gamma_t\ne\id$.

These common fixed points determine the form of all the maps $\gamma_t$. Indeed, let $\sigma$ be a M\"obius map that sends the two fixed points to $0$ and $\infty$, or, if they coincide, the fixed point to $\infty$. Then each nonconstant map $h_t=\sigma\circ\gamma_t\circ\sigma^{-1}$ is of the form $w\mapsto\kappa w$ with $\kappa\in\R\setminus\{0\}$, $w\mapsto\kappa w$ with $|\kappa|=1$, or $w\mapsto w+\kappa$ with $\kappa\in\R$, according to whether the fixed points are two distinct points of $\widehat\R$, a pair of complex conjugate points, or a double point of $\widehat\R$ (see, e.g., \cite[Chapter~3]{Needham1997}). Each of these model families contains an obvious group, and, since conjugation by $\sigma$ preserves composition, this is the geometric reason why the family $\{\gamma_t\}$ can be reparametrized as a semigroup. The next lemma makes this precise; it follows from the normal forms \ref{N1} and \ref{N2}, applied to $N=M(t)$. Since $\dot M$ is real, the zeros of $Q=Q_{\dot M}$ are of one of the kinds (a)--(d) of Section~\ref{sec:identity}, with $a=\dot a_1$, $b=\dot a_0$, $c=\dot b_1$ and $d=\dot b_0$.

\begin{lemma}[The maps when the family contains the identity]\label{lem:orbit-structure}
Let the family $\{\gamma_t\}$ satisfy $\gamma_\tau=\id$, so that $M(t)=I+(t-\tau)\dot M$ with $\dot M=\begin{psmallmatrix}\dot a_1&\dot a_0\\\dot b_1&\dot b_0\end{psmallmatrix}$, and let $Q(z)=\dot b_1z^2+(\dot b_0-\dot a_1)z-\dot a_0$, the polynomial whose zeros correspond to the eigenvectors of $\dot M$. Then exactly one of the following holds.
\begin{enumerate}[label=\textup{(\roman*)}]
\item $Q$ has two distinct zeros $p\ne q$ in $\widehat\C$, with $q=\infty$ if one of them is $\infty$. Then there is a nonconstant M\"obius function $m$ of $t$, with $m(\tau)=1$, such that $m(t)=0$, resp.\ $m(t)=\infty$, exactly when $\gamma_t\equiv p$, resp.\ $\gamma_t\equiv q$, and, for every real $t$ with $m(t)\ne0,\infty$,
\begin{equation}\label{eq:Wcoord}
W(\gamma_t(z))=m(t)\,W(z),\qquad W(z)=\frac{z-p}{z-q}\quad\bigl(W(z)=z-p\ \text{ if } q=\infty\bigr).
\end{equation}
If $p,q\in\widehat\R$, then $m$ is real; otherwise $q=\bar p$ and $|m(t)|=1$ for every real $t$.
\item $Q$ has a double zero $p$, and $p\in\widehat\R$. Then there is a nonconstant real M\"obius function $c$ of $t$, with $c(\tau)=0$, such that $c(t)=\infty$ exactly when $\gamma_t\equiv p$, and, for every real $t$ with $c(t)\ne\infty$,
\[
\frac1{\gamma_t(z)-p}=\frac1{z-p}+c(t)\quad(p\ne\infty),\qquad \gamma_t(z)=z+c(t)\quad(p=\infty).
\]
\end{enumerate}
\end{lemma}

\begin{proof}
Recall that $\delta=t-\tau$, and let $p,q$ be the zeros of $Q$, with corresponding eigenvalues $\mu_p,\mu_q$ of $\dot M$. Thus the eigenvalues of $M(t)=I+\delta\dot M$ are
\[
\lambda_p(t)=1+\delta\mu_p,\qquad \lambda_q(t)=1+\delta\mu_q.
\]
In particular, $\det M(t)=\lambda_p(t)\lambda_q(t)$. Moreover, with $L(z)=\dot b_1z+\dot b_0$, we have $\mu_p=L(p)$ and $\mu_q=L(q)$ (or $\mu_\infty=\dot a_1$, if $p$ or $q$ is $\infty$; see Section~\ref{sec:identity}). If $M(t)$ is invertible, then $\gamma_t$ is a nonconstant M\"obius map. If $M(t)$ is singular, then $M(t)\ne0$, since $\dot M$ is not a multiple of $I$; so $M(t)$ has rank one, and all the vectors $M(t)\begin{psmallmatrix}z\\1\end{psmallmatrix}$ lie in its image, a line. Hence $\gamma_t$ is constant, equal to the point of $\widehat\C$ that corresponds to this line.

\emph{(i).} Suppose that $p\ne q$. Then $\dot M$ has two linearly independent eigenvectors, and $\mu_p\ne\mu_q$; otherwise $\dot M$ would be a multiple of $I$. Hence
\[
m(t)=\frac{\lambda_q(t)}{\lambda_p(t)}=\frac{1+\delta\mu_q}{1+\delta\mu_p}
\]
is a nonconstant M\"obius function of $t$, with $m(\tau)=1$. If $M(t)$ is invertible, then $m(t)\ne0,\infty$, and \ref{N1} gives \eqref{eq:Wcoord}. If $M(t)$ is singular, then exactly one of $\lambda_p(t)$ and $\lambda_q(t)$ vanishes, since $\mu_p\ne\mu_q$; so, again by \ref{N1}, $\gamma_t\equiv p$ if $\lambda_q(t)=0$, that is, if $m(t)=0$, and $\gamma_t\equiv q$ if $\lambda_p(t)=0$, that is, if $m(t)=\infty$. Thus $m(t)=0$, resp.\ $m(t)=\infty$, exactly when $\gamma_t\equiv p$, resp.\ $\gamma_t\equiv q$. Finally, since $\dot M$ is real, so are the coefficients of $Q$; hence either $p,q\in\widehat\R$, and then $\mu_p$, $\mu_q$ and $m$ are real, or $p\notin\R$ and $q=\bar p$, and then $\mu_q=\overline{\mu_p}$. In the latter case $\mu_p\notin\R$, since $\mu_q\ne\mu_p$; so, for every real $t$, $\lambda_q(t)=\overline{\lambda_p(t)}\ne0$ and $|m(t)|=1$.

\emph{(ii).} Suppose that $Q$ has a double zero $p$. Since $Q$ has real coefficients, this is case (c) or (d) of Section~\ref{sec:identity}; in particular, $p\in\widehat\R$, and $\lambda_p(t)$ is the only eigenvalue of $M(t)$. If $\lambda_p(t)\ne0$, then \ref{N2} gives the stated form, with
\[
c(t)=\frac{b_1(t)}{\lambda_p(t)}=\frac{\delta\dot b_1}{1+\delta L(p)}\quad(p\ne\infty),\qquad c(t)=\frac{a_0(t)}{\lambda_p(t)}=\frac{\delta\dot a_0}{1+\delta\dot b_0}\quad(p=\infty).
\]
This $c$ is a real M\"obius function of $t$, with $c(\tau)=0$; it is nonconstant, since $\dot b_1\ne0$ in (c) and $\dot a_0\ne0$ in (d). So $c(t)=\infty$ exactly when $\lambda_p(t)=0$, and in that case $\gamma_t\equiv p$, again by \ref{N2}. Thus $c(t)=\infty$ exactly when $\gamma_t\equiv p$.
\end{proof}

In the lemma, $\sigma=W$, the map of \eqref{eq:Wcoord}, in (i), and $\sigma(z)=1/(z-p)$, or $\sigma(z)=z$ if $p=\infty$, in (ii); correspondingly, $h_t(w)=m(t)w$, resp.\ $h_t(w)=w+c(t)$. Thus composition of maps of the family corresponds to multiplication of their values of $m$, resp.\ addition of their values of $c$, and the maps $\psi_r=\gamma_{\rho(r)}$ form a semigroup whenever $m(\rho(r))=e^{\omega r}$, resp.\ $c(\rho(r))=\omega r$, for a constant $\omega\ne0$. The function $\rho$ of the proof of Theorem~\ref{thm:reparam} is of this kind: by \eqref{eq:exp-M}, the eigenvalues of $M(\rho(r))$ at $p$ and $q$ are proportional to $e^{\varepsilon r\mu_p}$ and $e^{\varepsilon r\mu_q}$, so that $m(\rho(r))=e^{\varepsilon(\mu_q-\mu_p)r}$ in (i), and similarly $c(\rho(r))$ is a constant multiple of $r$ in (ii). For the Ces\`aro operator, $p=0$, $q=1$, $m(t)=t$, and $\rho(r)=e^{-r}$ is the substitution of the Introduction.

\section{\texorpdfstring{The operators $T_t$ as a semigroup}{The operators as a semigroup}}\label{sec:lift-criterion}
We now ask the same question for the operators $T_tf=w_t\,(f\circ\gamma_t)$ of \eqref{eq:average}. By Theorem~\ref{thm:reparam} we may assume that the family $\{\gamma_t\}$ contains the identity, with $\gamma_\tau=\id$, and we use the normalized coefficients \eqref{eq:normalization}. By \eqref{eq:gamma-mobius}, $w_t=1/(g\widehat D_t)$, where $\widehat D_t(z)=b_1(t)z+b_0(t)$.

By \eqref{eq:T-Lambda}, the operators $T_t$ are the operators $\Lambda_{M(t)}$ divided by $g$, and, by Lemma~\ref{lem:Lambda}, a product of operators $\Lambda_N$ corresponds to the product of their matrices. So the matrices $e^{\varepsilon r\dot M}$ of \eqref{eq:exp-M}, which give the semigroup of maps in Theorem~\ref{thm:reparam}, also give a semigroup of operators, and these are constant multiples of the operators $\Lambda_{M(t)}=g\,T_t$. The factor $1/g$ does not depend on $t$, but it may depend on $z$; Theorem~\ref{thm:lift} shows that it obstructs the semigroup property unless $g$ is constant.

\begin{theorem}[When the operators form a semigroup]\label{thm:lift}
Let the maps $\gamma_t$ of $I$ contain the identity, and let $T_tf=w_t\,(f\circ\gamma_t)$. The following are equivalent.
\begin{enumerate}[label=\textup{(\roman*)}]
\item There are a reparametrization $\rho$ of $\gamma_t$ on some $[0,r_0)$ and nonzero constants $c_r$, such that the operators $S_r=c_rT_{\rho(r)}$ satisfy $S_rS_s=S_{r+s}$, pointwise, whenever $r,s,r+s\in[0,r_0)$.
\item The common factor $g$ is constant.
\end{enumerate}
When they hold, $\rho$ and $c_r$ can be chosen so that $S_r=\Lambda_{e^{r\dot M}}$ if $\tau<1$, and $S_r=\Lambda_{e^{-r\dot M}}$ if $\tau=1$.
\end{theorem}

\begin{proof}
(i)$\Rightarrow$(ii). Since the maps $\psi_r=\gamma_{\rho(r)}$ form a semigroup, $\gamma_{\rho(0)}=\psi_0=\id$, by the proof of Theorem~\ref{thm:reparam}; and since $\gamma_t=\id$ only for $t=\tau$ (Section~\ref{sec:orbits}), we have $\rho(0)=\tau$. Since $\gamma_\tau=\id$ and $\widehat D_\tau=1$, the operator $S_0=c_0T_\tau$ is the multiplication by $c_0w_\tau=c_0/g$. Now $S_0S_0=S_0$ gives $(c_0/g)^2=c_0/g$, hence $c_0/g\equiv1$, and $g$ is constant.

(ii)$\Rightarrow$(i). Let $g$ be constant, and let $\varepsilon$, $\nu$, $\rho$ and $r_0$ be as in the proof of Theorem~\ref{thm:reparam}; recall that $\varepsilon=1$ if $\tau<1$, and $\varepsilon=-1$ if $\tau=1$. Let $S_r=\Lambda_{e^{\varepsilon r\dot M}}$ for $0\le r<r_0$. By \eqref{eq:exp-M} and \eqref{eq:T-Lambda},
\[
S_r=\frac1{\nu(\varepsilon r)}\,\Lambda_{M(\rho(r))}=c_r\,T_{\rho(r)},\qquad\text{where } c_r=\frac g{\nu(\varepsilon r)}\ne0 .
\]
By Lemma~\ref{lem:Lambda}(ii), applied to the matrix $X=\varepsilon\dot M$, we have $S_rS_s=S_{r+s}$.
\end{proof}

If $g$ is not constant, the maps $\gamma_t$ can still be reparametrized as a semigroup, and so can the operators $g\,T_t=\Lambda_{M(t)}$, after multiplication by constants. But the operators $T_t$ themselves cannot. For example, the kernel $K(\zeta,z)=(2-z)\,(1-\zeta)$, with the endpoints $u\equiv0$ and $v=\id$ of the Ces\`aro operator, satisfies \eqref{eq:W} and has $K_u(z)=2-z$ and $K_v(z)=(2-z)\,(1-z)$. So, by \eqref{eq:ratio}, its maps $\gamma_t$ are those of the Ces\`aro operator, but $g(z)=2-z$, and its operators $T_t$ are those of the Ces\`aro operator divided by $2-z$.

By Section~\ref{sec:prelim}, the operators with the maps of $I$ are the operators $I/h$, with common factor $hg$; so the only one with a constant common factor, up to constant factors, is $gI$, when its kernel $K/g$ is of the form \eqref{eq:I}. Hence, by Theorem~\ref{thm:lift}, an operator of semigroup type is determined by its maps $\gamma_t$, up to a constant factor.

\part{The operators of semigroup type}\label{part:classification}

By Theorems~\ref{thm:reparam} and~\ref{thm:lift}, an operator $I$ is of semigroup type exactly when its maps $\gamma_t$ contain the identity and its common factor $g$ is constant. Accordingly, Section~\ref{sec:configurations} classifies the maps, using only the first condition, and Section~\ref{sec:classification} then requires $g$ to be constant; this determines the kernels $K$ and, in two of the three cases, also restricts the maps.

\section{\texorpdfstring{The three cases of the maps $\gamma_t$}{The three cases of the maps}}\label{sec:configurations}
In this section we assume that the family $\{\gamma_t\}$ contains the identity, with $\gamma_\tau=\id$, and that (C5) holds, that is, no $\gamma_t$ with $0<t<1$ is constant, as in all the examples of Table~\ref{tab:examples}. The coefficients of $\gamma_t$ are normalized as in \eqref{eq:normalization}.

By Lemma~\ref{lem:orbit-structure}, all the maps $\gamma_t$, $t\in\R$, are described by the single function $m$ (or $c$) of $t$. When the fixed points are real, the invertible members of this family with $m>0$ (all invertible members, if $Q$ has a double zero) are maps of a one-parameter group $\{\varphi_r\}$ of real M\"obius maps (Section~\ref{sec:lift}). The other members are constant maps or, when $m<0$, invertible maps that this group does not reach.

The endpoints $\gamma_0=u$ and $\gamma_1=v$ are affine maps with real coefficients, possibly constant, and they belong to this family. Since an invertible affine map other than the identity fixes $\infty$, this leaves only three possibilities.

\begin{theorem}[The three cases]\label{thm:configurations}
Concerning the form of $\gamma_t$, exactly one of the following holds.
\begin{enumerate}[label=\textup{(\Roman*)}]
\item\label{conf:I} \textbf{Two constant endpoints.} $0<\tau<1$, and $u\equiv p$ and $v\equiv q$ are constants, with $-1\le p<q\le1$. The family has the two distinct real fixed points $p$ and $q$ (the zeros of $Q$), and
\[
m(t)=\frac{t}{d(1-t)},\qquad d=\frac{\tau}{1-\tau}>0 .
\]
\item\label{conf:II} \textbf{One constant endpoint, maps not affine.} $\tau=1$, $v=\id$, and $u\equiv p$ is a constant, $p\in[-1,1]$. There are two possibilities.
\begin{itemize}
\item \emph{Two fixed points:} the second fixed point is $q\in\R\setminus\{p\}$, and
\[
m(t)=\frac{t}{d+(1-d)t},\qquad d>0.
\]
\item \emph{One fixed point:} $Q$ has a double zero, the only fixed point is $p$, and $c(t)=\kappa(1-t)/t$ with $\kappa\in\R\setminus\{0\}$.
\end{itemize}
\item\label{conf:III} \textbf{Affine maps.} $\tau=1$, $v=\id$, and the second fixed point is $q=\infty$. Then $\gamma_t(z)=p+m(t)(z-p)$, $u(z)=p+m_0(z-p)$ with $m_0\in[0,1)$, and
\[
m(t)=\frac{m_0d+(1-m_0d)t}{d+(1-d)t},\qquad d>0 .
\]
\end{enumerate}
\end{theorem}

In case \ref{conf:III} the value $m_0=0$ is allowed; then $u\equiv p$ is constant. If $m_0\ne0$, then $m_0=\lambda_1$ and $p=x_1/(1-\lambda_1)$ is the fixed point of $u$. So cases \ref{conf:II} and \ref{conf:III} are not separated by whether $u$ is constant, but by where the second fixed point lies.

\begin{proof}
The endpoints $u=\gamma_0$ and $v=\gamma_1$ are distinct affine members of the family $\{\gamma_t\}_{t\in\R}$ of Lemma~\ref{lem:orbit-structure}, and they map $\D$ into $\overline\D$; in particular, a constant endpoint lies in $[-1,1]$. We first find the affine members. By Lemma~\ref{lem:orbit-structure}, every member is either constant, with value a fixed point of the family, or invertible, with the same fixed points as the family. Since an invertible affine map fixes $\infty$, and a M\"obius map other than $\id$ has at most two fixed points (Section~\ref{sec:identity}), the affine members are $\id$, the constant members, and, if $\infty$ is a fixed point of the family, all invertible members. We now go through the cases of Lemma~\ref{lem:orbit-structure}, recalling that $\gamma_t\equiv p$ exactly when $m(t)=0$, or $c(t)=\infty$; that $\gamma_t\equiv q$ exactly when $m(t)=\infty$; and that $\gamma_t=\id$ exactly when $m(t)=1$, or $c(t)=0$.

\emph{Non-real fixed points, or a double fixed point at $\infty$.} In the first case there are no constant members, and no invertible member other than $\id$ fixes $\infty$; so $\id$ is the only affine member. In the second case the members are the translations $z\mapsto z+c(t)$, and $|c|+1\le1$ forces $c=0$. In both cases $u=v=\id$, which is impossible.

\emph{A double fixed point $p\in\R$.} The affine members are $\id$ and the constant $p$, so $\{u,v\}=\{\id,p\}$; by our labeling, $v=\id$, and so $\tau=1$. Then $c(1)=0$ and $c(0)=\infty$, so $c(t)=\kappa(1-t)/t$ with $\kappa\ne0$. This is case \ref{conf:II} with one fixed point.

\emph{Two fixed points $p,q\in\R$.} The affine members are $\id$ and the constants $p$ and $q$. If $u$ and $v$ are both constant, we name the fixed points so that $u\equiv p$ and $v\equiv q$; then $p<q$ by our labeling, and $\tau\ne0,1$. The conditions $m(0)=0$, $m(1)=\infty$ and $m(\tau)=1$ give $m(t)=t/(d(1-t))$ with $d=\tau/(1-\tau)>0$; this is case \ref{conf:I}.

Otherwise one endpoint is $\id$ and the other is constant, equal to a fixed point, which we call $p$. By our labeling, $v=\id$, and so $\tau=1$. The conditions $m(0)=0$ and $m(1)=1$ give $m(t)=t/(d+(1-d)t)$, where $d\ne0$ because $m$ is not constant. Moreover $d>0$ by (C5): for $d<0$, the pole $d/(d-1)$ of $m$ lies in $(0,1)$, and there $\gamma_t\equiv q$. This is case \ref{conf:II} with two fixed points.

\emph{Fixed points $p\in\R$ and $q=\infty$.} Now every member fixes $\infty$, and $\gamma_t(z)=p+m(t)(z-p)$. Here $m(t)\ne\infty$ for $t\in[0,1]$, since, by Lemma~\ref{lem:orbit-structure}, $m(t)=\infty$ means $\gamma_t\equiv\infty$, that is, $\widehat D_t\equiv0$, which \eqref{eq:standing} excludes. So $m$ is monotone on $[0,1]$, and $m(\tau)=1$ lies between $m(0)$ and $m(1)$, the slopes of $u$ and $v$, which lie in $[-1,1]$. Hence one of them equals $1$, that is, one endpoint is the identity; by our labeling, $v=\id$, and so $\tau=1$.

The slope $m_0=m(0)$ of $u$ lies in $[-1,1)$, and $m_0\ge0$ by (C5), since otherwise $m$ vanishes, that is, $\gamma_t\equiv p$, at some $t\in(0,1)$. The real M\"obius functions with $m(0)=m_0$ and $m(1)=1$ are those of case \ref{conf:III} with $d\in\R$; such a function is nonconstant exactly when $d\ne0$, and it has no pole in $[0,1]$ exactly when $d>0$. This is case \ref{conf:III}.

Finally, the cases exclude each other: $\tau\in(0,1)$ only in \ref{conf:I}, and \ref{conf:II} and \ref{conf:III} differ in the second fixed point.
\end{proof}

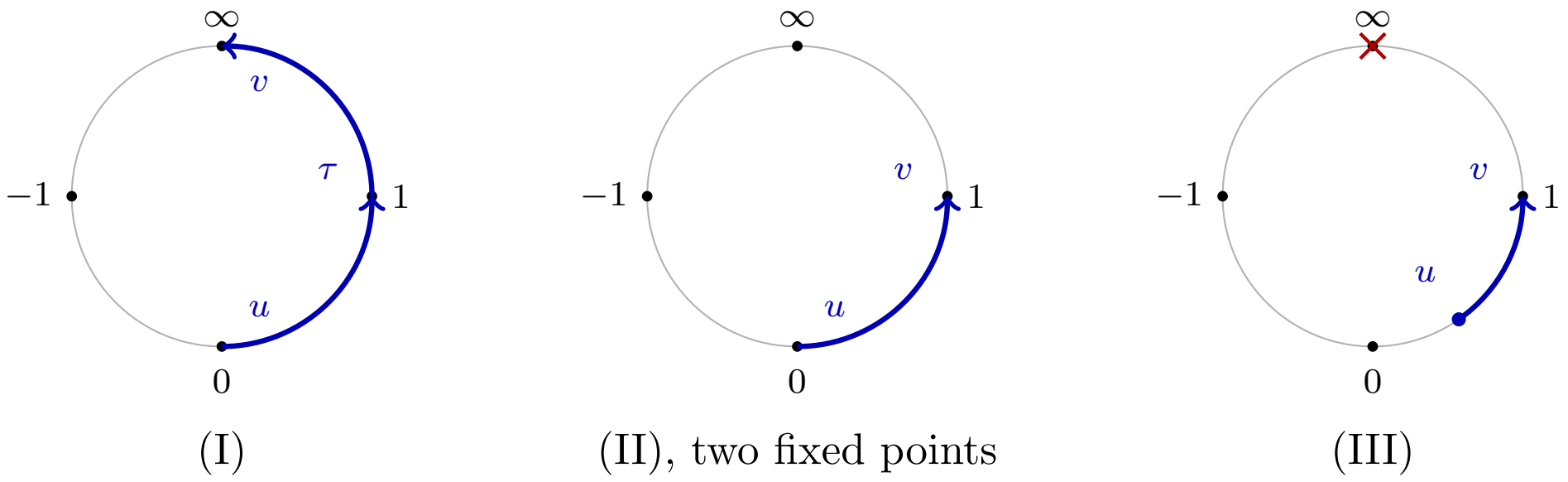
\begin{figure}[ht]
\centering
\begin{tikzpicture}[scale=1.0, every node/.style={font=\scriptsize}]
\foreach \x/\ttl in {0/{(I)},4.6/{(II), two fixed points},9.2/{(III)}}{
  \draw[gray!60] (\x,0) circle (1.2);
  \fill (\x,-1.2) circle (1.2pt); \fill (\x+1.2,0) circle (1.2pt);
  \fill (\x,1.2) circle (1.2pt); \fill (\x-1.2,0) circle (1.2pt);
  \node[below] at (\x,-1.25) {$0$};
  \node[right] at (\x+1.22,0) {$1$};
  \node[above] at (\x,1.22) {$\infty$};
  \node[left] at (\x-1.22,0) {$-1$};
  \node[font=\small] at (\x,-2.05) {\ttl};
}
\draw[very thick,blue!70!black,->] (0,-1.2) arc (-90:0:1.2);
\draw[very thick,blue!70!black,->] (1.2,0) arc (0:90:1.2);
\node[blue!70!black] at (0.3,-0.9) {$u$};
\node[blue!70!black] at (0.3,0.9) {$v$};
\node[blue!70!black] at (0.85,0.2) {$\tau$};
\draw[very thick,blue!70!black,->] (4.6,-1.2) arc (-90:0:1.2);
\node[blue!70!black] at (4.9,-0.9) {$u$};
\node[blue!70!black] at (5.45,0.2) {$v$};
\draw[very thick,blue!70!black,->] (9.2,0) ++(-55:1.2) arc (-55:0:1.2);
\fill[blue!70!black] (9.2,0) ++(-55:1.2) circle (1.6pt);
\node[blue!70!black] at (9.62,-0.62) {$u$};
\node[blue!70!black] at (10.05,0.2) {$v$};
\draw[red!70!black,thick] (9.1,1.1) -- (9.3,1.3) (9.1,1.3) -- (9.3,1.1);
\end{tikzpicture}
\caption{The values $m(t)$, $0\le t\le1$, drawn on a circle that represents the real line together with the point $\infty$. The arrow runs from $t=0$ to $t=1$, and the value $m=1$ is the identity map. In \ref{conf:I} the path runs from $u\equiv p$ ($m=0$) through the identity, at $t=\tau$, to $v\equiv q$ ($m=\infty$). In \ref{conf:II} it runs directly from $u\equiv p$ to $v=\id$. In \ref{conf:III} it runs from $m_0\in[0,1)$, the value for $u$, to $v=\id$; the value $m=\infty$ is excluded by \eqref{eq:standing}. The case of one fixed point is not shown.}
\label{fig:configurations}
\end{figure}

The function $m$ (or $c$) describes the whole family $\gamma_t$, $0\le t\le1$, and, by (C5), $0<m(t)<\infty$ (or $c(t)$ is finite) for $0<t<1$. Figure~\ref{fig:configurations} shows the three cases.

The next lemma gives cases in which the maps $\gamma_t$ map the disc into itself. By Remark~\ref{rem:selfmaps-coverage}, its cases contain every well-posed operator of semigroup type; so Lemma~\ref{lem:average-derivation} applies to all of them.

\begin{lemma}[Self-maps of the disc]\label{lem:selfmaps}
In each of the following cases, $\gamma_t(\D)\subseteq\D$ for every $t\in(0,1)$:
\begin{enumerate}[label=\textup{(\roman*)}]
\item case \ref{conf:I} with $p=-1$ and $q=1$;
\item case \ref{conf:II} with two fixed points and $q\notin(-1,1)$;
\item case \ref{conf:III}.
\end{enumerate}
\end{lemma}

\begin{proof}
(i), (ii). Let $W(z)=(z-p)/(z-q)$ and $V=W(\D)$. Since $W(\gamma_t(z))=m(t)\,W(z)$ and $W$ is a bijection of $\widehat\C$, we have $\gamma_t(\D)\subseteq\D$ if and only if $m(t)V\subseteq V$. In (i), $V=\{\re w<0\}$ and $m(t)=t/(d(1-t))>0$ for $0<t<1$, so $m(t)V=V$. In (ii), the pole $q$ of $W$ does not lie in $\D$, so $V$ is an open disc or half-plane; moreover, $0=W(p)\in\overline V$, since $p\in[-1,1]$, and $0<m(t)<1$ for $0<t<1$, since $d>0$. Since $V$ is open and convex and $0\in\overline V$, it follows that $m(t)V\subseteq V$.

(iii). Here $\gamma_t(z)=p+m(t)(z-p)$ and $u(z)=p+m_0(z-p)$, where $m$ increases from $m_0$ to $1$ on $[0,1]$. So, for $0<t<1$, $\gamma_t=(1-\theta)u+\theta\,\id$ with $\theta=(m(t)-m_0)/(1-m_0)\in(0,1)$, and therefore $|\gamma_t(z)|\le(1-\theta)|u(z)|+\theta|z|<1$ for $z\in\D$, since $|u|\le1$ on $\D$.
\end{proof}

\section{The operators of semigroup type}\label{sec:classification}
Theorem~\ref{thm:configurations} describes the maps $\gamma_t$. We now find the kernels $K$ that produce them with a constant common factor $g$. As we saw in Section~\ref{sec:prelim}, the maps determine the ratio $K_u/K_v$, and this ratio determines $K$ up to a factor that depends on $z$. In each case of Theorem~\ref{thm:configurations}, clearing the denominator of $m$ or $c$ in
\[
\gamma_t(z)=\frac{q\,m(t)(z-p)-p(z-q)}{m(t)(z-p)-(z-q)},\qquad p+\frac{z-p}{1+c(t)(z-p)},\qquad p+m(t)(z-p),
\]
respectively, gives a matrix $\widehat M(t)$ that is affine in $t$ and represents $\gamma_t$. Its bottom row is
\begin{equation}\label{eq:Dhat}
\widehat D_t(z)=\begin{cases}
d(1-t)(z-q)-t(z-p) & \text{in \ref{conf:I}},\\
\bigl(d+(1-d)t\bigr)(z-q)-t(z-p) & \text{in \ref{conf:II}, two fixed points},\\
t+\kappa(1-t)(z-p) & \text{in \ref{conf:II}, one fixed point},\\
d+(1-d)t & \text{in \ref{conf:III}}.
\end{cases}
\end{equation}
From now on, $\widehat D_t$ denotes \eqref{eq:Dhat}; by the next lemma, $D_t=g\widehat D_t$, where $g$ is, up to a constant factor, the common factor of Section~\ref{sec:prelim}. Since $D_0=K_v$ and $D_1=K_u$, this gives two equations for the kernel $K$ and the common factor $g$.

\begin{lemma}[Equations for the kernel]\label{lem:kernel-equations}
Fix one of the cases of Theorem~\ref{thm:configurations}, with its data, its endpoints $u$, $v$ and its $\widehat D_t$. A kernel $K$ produces this family $\{\gamma_t\}$ if and only if there is a polynomial $g\not\equiv0$ with
\begin{equation}\label{eq:kernel-equations}
K_v(z)=g(z)\,\widehat D_0(z),\qquad K_u(z)=g(z)\,\widehat D_1(z).
\end{equation}
Equivalently, since $K$ is affine in $\zeta$,
\begin{equation}\label{eq:kernel-interp}
\bigl(v(z)-u(z)\bigr)\,K(\zeta,z)=g(z)\,\bigl[\widehat D_1(z)\,\bigl(v(z)-\zeta\bigr)+\widehat D_0(z)\,\bigl(\zeta-u(z)\bigr)\bigr].
\end{equation}
Then $D_t=g\widehat D_t$, the weight is $w_t=1/(g\widehat D_t)$, that is, $T_t=\frac1g\,\Lambda_{\widehat M(t)}$, and $g$ is, up to a constant factor, the common factor $\gcd(K_u,K_v)$ of Section~\ref{sec:prelim}.
\end{lemma}

\begin{proof}
Let $\widehat N_t$ be the top row of $\widehat M(t)$. This matrix represents $\gamma_0=u$ and $\gamma_1=v$, and $\widehat D_0,\widehat D_1\not\equiv0$; so $\widehat N_0=u\widehat D_0$ and $\widehat N_1=v\widehat D_1$. Since $\widehat N_t$ and $\widehat D_t$ are affine in $t$, it follows that $\widehat N_t=(1-t)u\widehat D_0+tv\widehat D_1$ and $\widehat D_t=(1-t)\widehat D_0+t\widehat D_1$; so the computation that gives \eqref{eq:ratio}, with the weights $(1-t)\widehat D_0$ and $t\widehat D_1$, shows that
\[
\frac{\gamma_t-u}{v-\gamma_t}=\frac{t\,\widehat D_1}{(1-t)\,\widehat D_0}.
\]
Moreover, by \eqref{eq:Dhat}, $\widehat D_0$ and $\widehat D_1$ have no common zero.

Suppose first that $K$ produces this family. Comparing with \eqref{eq:ratio} gives $K_u\widehat D_0=K_v\widehat D_1$. Since $\widehat D_0$ and $\widehat D_1$ have no common zero, $\widehat D_0$ divides $K_v$; so $K_v=g\widehat D_0$ for a polynomial $g$, which is not identically zero since $K_v\not\equiv0$, and then $K_u=g\widehat D_1$. Conversely, \eqref{eq:kernel-equations} gives
\[
\begin{aligned}
D_t&=(1-t)K_v+tK_u=g\bigl[(1-t)\widehat D_0+t\widehat D_1\bigr]=g\widehat D_t,\\
N_t&=(1-t)K_vu+tK_uv=g\bigl[(1-t)u\widehat D_0+tv\widehat D_1\bigr]=g\widehat N_t,
\end{aligned}
\]
so $K$ produces the maps $\gamma_t=\widehat N_t/\widehat D_t$. In both cases $D_t=g\widehat D_t$, and $\gcd(K_u,K_v)=\gcd(g\widehat D_0,g\widehat D_1)$ is $g$, up to a constant factor. Finally, $K$ is affine in $\zeta$ and takes the values $K_u(z)$ and $K_v(z)$ at $\zeta=u(z)$ and $\zeta=v(z)$; so \eqref{eq:kernel-equations} is equivalent to \eqref{eq:kernel-interp}.
\end{proof}

By \eqref{eq:kernel-interp}, the maps $\gamma_t$ and the polynomial $g$ determine the kernel. When $g$ is constant, it remains to see when the right side of \eqref{eq:kernel-interp} is divisible by $v-u$.

\begin{theorem}[The operators of semigroup type]\label{thm:main-classification}
Let $I$ be of semigroup type. Then the maps $\gamma_t$ have two distinct fixed points $p$ and $q$ in $\widehat\R$, and exactly one of the following holds, with the notation of Theorem~\ref{thm:configurations}.
\begin{enumerate}[label=\textup{(\Roman*)}]
\item Case \ref{conf:I}, with
\begin{equation}\label{eq:branch1-solution}
K(\zeta,z)=\alpha\,(\zeta-p)(z-q)+\beta\,(\zeta-q)(z-p),\qquad \alpha\beta>0 .
\end{equation}
Then
\[
g=\beta(q-p),\qquad d=\frac\alpha\beta,\qquad \tau=\frac d{1+d}=\frac\alpha{\alpha+\beta}.
\]
Here $A(\zeta)=\alpha(\zeta-p)+\beta(\zeta-q)$; so $A_1=\alpha+\beta\ne0$, and the zero of $A$ lies strictly between $p$ and $q$.
\item Case \ref{conf:II} with two fixed points and $d=1$, with $K(\zeta,z)=g\,(\zeta-q)$. So $I$ is a constant multiple of
\[
\mathcal O_{a,r_2}(f)(z)=\frac1{z-a}\int_a^z\frac{f(\zeta)}{r_2-\zeta}\,d\zeta,\qquad a=p,\ r_2=q .
\]
\item Case \ref{conf:III} with $d=1$, with $K\equiv g$ constant. So $I$ is a constant multiple of
\[
\mathcal R_u(f)(z)=\frac1{z-u(z)}\int_{u(z)}^zf(\zeta)\,d\zeta .
\]
If $u\equiv a$ is constant ($m_0=0$), we also write $\mathcal R_u=\mathcal O_{a,\infty}$.
\end{enumerate}
Conversely, each of these kernels gives an operator of semigroup type. The three families depend on four, three and three real parameters, respectively; these counts include a constant factor of the kernel and do not take into account the well-posedness conditions of Section~\ref{sec:lifted}.
\end{theorem}

\begin{proof}
By Theorem~\ref{thm:configurations} and Lemma~\ref{lem:kernel-equations}, the operator falls into exactly one case, and its kernel satisfies \eqref{eq:kernel-interp} with a constant $g\ne0$. We evaluate \eqref{eq:kernel-interp} in each case, with $\widehat D_0$ and $\widehat D_1$ from \eqref{eq:Dhat}.

\emph{Case \ref{conf:I}.} Here $u\equiv p$, $v\equiv q$, $\widehat D_0=d(z-q)$ and $\widehat D_1=-(z-p)$, so \eqref{eq:kernel-interp} reads
\[
(q-p)\,K(\zeta,z)=g\,\bigl[d\,(\zeta-p)(z-q)+(\zeta-q)(z-p)\bigr].
\]
This is \eqref{eq:branch1-solution}, with $\beta=g/(q-p)$ and $\alpha=d\beta$; and $d>0$ means $\alpha\beta>0$. In this case $g$ is automatically constant, since $v-u$ is constant and $K$ is affine in $z$. Finally, $\tau=d/(1+d)$ by Theorem~\ref{thm:configurations}.

\emph{Case \ref{conf:II}.} Here $u\equiv p$ and $v=\id$. With two fixed points, $\widehat D_0=d(z-q)$ and $\widehat D_1=p-q$, so \eqref{eq:kernel-interp} reads
\[
(z-p)\,K(\zeta,z)=g\,\bigl[(p-q)(z-\zeta)+d\,(z-q)(\zeta-p)\bigr].
\]
At $z=p$ the left side vanishes, and the right side equals $g(d-1)(p-q)(\zeta-p)$; so $d=1$. Then the right side is $g(z-p)(\zeta-q)$, and $K(\zeta,z)=g(\zeta-q)$.

The case of one fixed point does not occur. Indeed, then $\widehat D_0=\kappa(z-p)$ and $\widehat D_1=1$, so the right side of \eqref{eq:kernel-interp} is $g\,\bigl[(z-\zeta)+\kappa(z-p)(\zeta-p)\bigr]$, which equals $g(p-\zeta)\not\equiv0$ at $z=p$. So the maps have two distinct fixed points.

\emph{Case \ref{conf:III}.} Here $v=\id$, $u(z)=p+m_0(z-p)$, $\widehat D_0=d$ and $\widehat D_1=1$, so \eqref{eq:kernel-interp} reads
\[
(1-m_0)(z-p)\,K(\zeta,z)=g\,\bigl[(z-\zeta)+d\,(\zeta-u(z))\bigr].
\]
At $z=p$, where $u(p)=p$, the right side equals $g(1-d)(p-\zeta)$; so $d=1$. Then the right side is $g\,(z-u(z))=g(1-m_0)(z-p)$, and $K\equiv g$.

Conversely, each stated kernel satisfies \eqref{eq:kernel-equations} with a constant $g$. So, by Lemma~\ref{lem:kernel-equations}, it produces the maps of its case, which contain the identity, and the operator is of semigroup type. Since the case is determined by the maps, the three families do not overlap.

The families are parametrized injectively by $(p,q,\alpha,\beta)$, $(p,q,g)$ and $(x_1,\lambda_1,g)$, respectively, over sets with nonempty interior in $\R^4$, $\R^3$ and $\R^3$; this gives the numbers of parameters.
\end{proof}

In particular, the family of an operator of semigroup type can be read off its kernel (Table~\ref{tab:classification}). The classical operators fit into the classification with $p=-1$, $q=1$ ($H_0$), $p=0$, $q=1$ ($\mathcal C$), $p=1$, $q=-1$ ($\mathcal J$) and $p=1$, $m_0=0$ ($\mathcal A$). The criterion applies only to operators of semigroup type: the Hilbert matrix operator $\mathcal H$ has the same kernel as $H_0$, so that $A_1\ne0$, but its maps $\gamma_t$ do not contain the identity (Corollary~\ref{cor:hilbert}).

\begin{table}[ht]
\footnotesize
\begin{tabular}{@{}lllll@{}}
\toprule
Family & Coefficients & Kernel $K(\zeta,z)$ & Well-posed members & Classical members\\
\midrule
\ref{conf:I} & $A_1\ne0$ & $\alpha(\zeta-p)(z-q)+\beta(\zeta-q)(z-p)$, $\alpha\beta>0$ & $\mathcal P_b$ & $H_0$\\
\ref{conf:II} & $A_1=0\ne B_1$ & $g\,(\zeta-q)$ & $\mathcal O_{a,r_2}$ & $\mathcal C$, $\mathcal J$\\
\ref{conf:III} & $A_1=B_1=0$ & $g$ & $\mathcal R_u$ & $\mathcal A$\\
\bottomrule
\end{tabular}
\caption{The three families of operators of semigroup type (Theorem~\ref{thm:main-classification}); the well-posed members are given up to constant factors (Section~\ref{sec:lifted}).}
\label{tab:classification}
\end{table}

\section{A common formula}\label{sec:lift}
Theorem~\ref{thm:main-classification} describes the operators of semigroup type; we now write them through a group of weighted composition operators. By that theorem, the maps $\gamma_t$ have two fixed points $p\ne q$ in $\widehat\R$. Let $E_p$ and $E_q$ be the projections of the pair $(p,q)$ (Section~\ref{sec:orbits}), and, for $r\in\R$, let
\[
\Phi_r=e^{r/2}E_p+e^{-r/2}E_q,\qquad \varphi_r=\gamma_{\Phi_r},\qquad U_rf=\Lambda_{\Phi_r}f=(\varphi_r')^{1/2}\,(f\circ\varphi_r) .
\]
Then $\Phi_r\Phi_s=\Phi_{r+s}$; so $\{\varphi_r\}_{r\in\R}$ is a one-parameter group of real M\"obius maps, that is, $\varphi_0=\id$ and $\varphi_r\circ\varphi_s=\varphi_{r+s}$ for $r,s\in\R$, and, by \ref{N1}, $W(\varphi_r(z))=e^{-r}W(z)$, with $W$ as in \eqref{eq:Wcoord}. Here $(\varphi_r')^{1/2}$ denotes the weight of $\Lambda_{\Phi_r}$. Since $\det\Phi_r=1$, it is a square root of $\varphi_r'$, the one that is continuous in $r$ and equal to $1$ at $r=0$:
\[
(\varphi_r')^{1/2}(z)=\frac{e^{-r/2}(p-q)}{(z-q)-e^{-r}(z-p)}\quad(p,q\text{ finite}),\qquad (\varphi_r')^{1/2}(z)=e^{-r/2}\quad(q=\infty).
\]
We keep the letter $T_t$ for the operators of \eqref{eq:average}. After a change of parameter $t=t(r)$, the matrix of $\gamma_t$ is a constant multiple of $\Phi_r$; so the operators $T_t$ differ from the operators $U_r$ only by scalar factors.

\begin{theorem}[A common formula]\label{thm:unified}
Let $I$ be of semigroup type. Then $U_{r+s}f=U_r(U_sf)$ for all $r,s\in\R$, wherever both sides are defined, and
\[
\frac{\partial}{\partial r}U_rf\Big|_{r=0}=\Gamma f,\qquad \Gamma f=Gf'+\tfrac12G'f,\qquad G=\frac{\partial\varphi_r}{\partial r}\Big|_{r=0} .
\]
So $\{U_r\}_{r\in\R}$ is a group of weighted composition operators with generator $\Gamma$. Moreover,
\[
I(f)(z)=\frac1g\int_\Omega\varrho(r)\,(U_rf)(z)\,dr ,
\]
with the interval $\Omega$ and the density $\varrho$ of Table~\ref{tab:unified}. This representation holds at every $z\in\D$ at which Lemma~\ref{lem:average-derivation} applies. Here $g$ is the constant of Theorem~\ref{thm:main-classification}.
\end{theorem}

\begin{table}[ht]
\footnotesize
\begin{tabular}{@{}llll@{}}
\toprule
Case & $\Omega$ & $t(r)$ & $\varrho(r)$\\
\midrule
\ref{conf:I} & $\R$ & $\dfrac{de^{-r}}{1+de^{-r}}$ & $\dfrac{e^{-r/2}}{(p-q)(1+de^{-r})}$\\[8pt]
\ref{conf:II} & $(0,\infty)$ & $e^{-r}$ & $\dfrac{e^{-r/2}}{p-q}$\\[8pt]
\ref{conf:III} & $(0,\log(1/m_0))$ & $\dfrac{e^{-r}-m_0}{1-m_0}$ & $\dfrac{e^{-r/2}}{1-m_0}$\\
\bottomrule
\end{tabular}
\caption{The interval $\Omega$, the change of parameter $t(r)$ and the density $\varrho$ of Theorem~\ref{thm:unified}; here $\log(1/m_0)=\infty$ if $m_0=0$.}
\label{tab:unified}
\end{table}

Only $\Omega$, $t(r)$ and the density $\varrho$ depend on the case (Table~\ref{tab:unified}); $\varrho$ combines the Jacobian $|t'(r)|$ of the change of parameter with the scalar factor that relates the weight $1/\widehat D_{t(r)}$ to $(\varphi_r')^{1/2}$. The interval $\Omega$ reflects the endpoints: by the proof of Theorem~\ref{thm:unified}, $\gamma_{t(r)}=\varphi_r$, and, as $r$ increases through $\Omega$, $t(r)$ decreases from $1$ to $0$ and the maps $\varphi_r$ run from $v$ to $u$; the identity is $\varphi_0$. A constant endpoint is a fixed point of the group, which $\varphi_r$ approaches only as $r\to\pm\infty$, whereas a nonconstant endpoint $u=\varphi_{\log(1/m_0)}$ is reached at a finite $r$. In particular, $t=t(r)$ reaches every map $\gamma_t$, $0<t<1$.

\begin{proof}
\emph{The group.} We have $\Phi_r=e^{rX}$ with $X=\tfrac12(E_p-E_q)$. So Lemma~\ref{lem:Lambda}(ii) gives $U_r(U_sf)=U_{r+s}f$ and $\partial_rU_rf|_{r=0}=-Q_Xf'-(x_{21}z+x_{22})f$. Here $-Q_X=\partial_r\varphi_r|_{r=0}=G$, and $x_{21}z+x_{22}=\tfrac12Q_X'(z)$, since the trace of $X$ is zero. This gives $\Gamma f=Gf'+\tfrac12G'f$.

\emph{The formula.} Let $\widehat M(t)$ be the matrix of Section~\ref{sec:classification}, with bottom row \eqref{eq:Dhat}, so that $T_t=\frac1g\Lambda_{\widehat M(t)}$ (Lemma~\ref{lem:kernel-equations}). Its eigenvalue at a fixed point $\zeta\in\R$ is $\widehat D_t(\zeta)$, and at $\infty$ it is the top left entry (Section~\ref{sec:identity}). By Theorem~\ref{thm:main-classification}, $d=1$ in cases \ref{conf:II} and \ref{conf:III}; so, by \eqref{eq:Dhat} and \eqref{eq:spectral}, in the three cases
\[
\widehat M(t)=(p-q)\bigl[d(1-t)E_p+tE_q\bigr],\qquad (p-q)\bigl[E_p+tE_q\bigr],\qquad E_p+\bigl(m_0+(1-m_0)t\bigr)E_\infty .
\]
That is, $\widehat M(t)=\lambda_p(t)\bigl[E_p+m(t)E_q\bigr]$ for $0<t<1$, where $\lambda_p(t)$ is the eigenvalue at $p$, and $m(t)=t/(d(1-t))$, $m(t)=t$ and $m(t)=m_0+(1-m_0)t$, respectively. We define $t(r)$ by $m(t(r))=e^{-r}$; this gives the functions $t(r)$ of Table~\ref{tab:unified}. Since $d>0$ and $m_0\ge0$, $t$ is a decreasing bijection of $\Omega$ onto $(0,1)$. Moreover,
\[
\widehat M(t(r))=\kappa(r)\,\Phi_r,\qquad \kappa(r)=e^{-r/2}\lambda_p(t(r)),
\]
so that $\gamma_{t(r)}=\varphi_r$ and $T_{t(r)}=U_r/(g\,\kappa(r))$. So the substitution $t=t(r)$ in the integral of Lemma~\ref{lem:average-derivation} gives
\[
I(f)(z)=\int_0^1(T_tf)(z)\,dt=\frac1g\int_\Omega\frac{|t'(r)|}{\kappa(r)}\,(U_rf)(z)\,dr ,
\]
and $\varrho=|t'|/\kappa$ is the function of Table~\ref{tab:unified}.
\end{proof}

Theorem~\ref{thm:unified} identifies the semigroup of Theorem~\ref{thm:lift}. If $\mu_p$ and $\mu_q$ are the eigenvalues of $\dot M$ at $p$ and $q$, then, by \eqref{eq:spectral}, $e^{r\dot M}=e^{r\mu_p}E_p+e^{r\mu_q}E_q$ is a constant multiple of $\Phi_{(\mu_p-\mu_q)r}$. So that semigroup is, up to constant factors and a change of scale in $r$, the group $\{U_r\}$ restricted to a half-line; in the parameter $r$ of Theorem~\ref{thm:unified}, it is defined on the whole half-line, except for $\mathcal R_u$ with $0<\lambda_1<1$, where it is defined for $0\le r\le\log(1/\lambda_1)$.

\begin{remark}[The multiplicative form]\label{rem:hausdorff}
In the parameter $m=e^{-r}$, with $W_m=\Lambda_{E_p+mE_q}$, so that $W_mW_{m'}=W_{mm'}$ and $U_r=e^{-r/2}\,W_{e^{-r}}$, the formula of Theorem~\ref{thm:unified} becomes $I(f)=\frac1g\int_0^\infty k(m)\,W_mf\,dm$, where $k$ is a constant multiple of $1/(1+dm)$, $m>0$, in case \ref{conf:I}, and of the indicator function of $(0,1)$, resp.\ $(m_0,1)$, in cases \ref{conf:II} and \ref{conf:III}. For $(p,q)=(0,1)$, the operators $\int_0^1W_m\,d\mu(m)$, with a measure $\mu$, are the Hausdorff matrices of \cite{GalanopoulosSiskakis2001}; and, up to constant factors, the kernels of cases \ref{conf:II} and \ref{conf:I}, the latter with $d=1$, are those of Hardy's and Hilbert's inequalities \cite[Chapter~IX]{HardyLittlewoodPolya1952}.
\end{remark}

\section{The well-posed operators of semigroup type}\label{sec:lifted}
By Theorem~\ref{thm:main-classification}, the operators of semigroup type, well-posed or not, form three families, one for each case. In this section we determine the well-posed ones: the operators $\mathcal P_b$ of case \ref{conf:I} (Section~\ref{sec:branch1}), the operators $\mathcal O_{a,r_2}$ of case \ref{conf:II} (Section~\ref{sec:canonical}), and the operators $\mathcal R_u$ of case \ref{conf:III} (Section~\ref{sec:branch3}). Each subsection follows the same order: a proposition gives the well-posed operators, their parameters and the conditions on them; a theorem gives their representation through a group or a semigroup, with its generator; and a proposition decides whether they are resolvents of this generator, in the sense of Section~\ref{sec:sg-defs}. We compare the three families in Section~\ref{sec:comparison}.

\subsection{Semigroups and resolvents}\label{sec:sg-defs}
Semigroups $\{S_r\}_{r\ge0}$ and groups $\{S_r\}_{r\in\R}$ of weighted composition operators, and their generators $\Gamma f=\partial_rS_rf|_{r=0}$, are meant pointwise, as identities between holomorphic functions wherever both sides are defined; the maps of a group need not map $\D$ into itself. Here we do not regard them as strongly continuous semigroups on a Banach space. So, for $\mu\in\C$ and $f\in H^\infty(\D)$, we call
\[
(\mu-\Gamma)^{-1}f=\int_0^\infty e^{-\mu r}S_rf\,dr
\]
the \emph{resolvent}, whenever the integral converges locally uniformly in $\D$. Differentiating $S_s(\mu-\Gamma)^{-1}f=e^{\mu s}\int_s^\infty e^{-\mu r}S_rf\,dr$ at $s=0$ shows that it is a right inverse of $\mu-\Gamma$. Here, as usual, a constant $\mu$ stands for $\mu$ times the identity operator; for instance, $1-\Gamma$ is the identity operator minus $\Gamma$. An operator $I$ is a \emph{resolvent of $\Gamma$} if there are constants $\mu\in\C$ and $c\ne0$ with $If=c\,(\mu-\Gamma)^{-1}f$ for every $f\in H^\infty(\D)$.

\subsection{\texorpdfstring{The family $\mathcal P_b$}{The family P}}\label{sec:branch1}

\begin{proposition}[The well-posed members of family (I)]\label{prop:branch1-wellposed}
A member of family \ref{conf:I} is well-posed if and only if $p=-1$ and $q=1$. Up to constant factors, these are the operators
\[
\mathcal P_b(f)(z)=\frac12\int_{-1}^1\frac{f(\zeta)}{(\zeta-b)(z+b)-(1-b^2)}\,d\zeta ,\qquad -1<b<1,
\]
that is, the members with $A_1=1$, $A_2=-b$, $B_1=b$, $B_2=-1$, $x_1=-1$ and $x_2=1$. In particular, $\mathcal P_0=-H_0$, and $\gamma_\tau=\id$ for $\tau=\tfrac{1-b}2$.
\end{proposition}

\begin{proof}
Here $u\equiv x_1=p$ and $v\equiv x_2=q$, with $x_1<x_2$, so the path of integration is the fixed segment $[x_1,x_2]$, and condition \eqref{eq:W} says that $K\ne0$ on $[x_1,x_2]\times\D$.

For $\zeta\in[x_1,x_2]$, $K(\zeta,z)=A(\zeta)z+B(\zeta)$ vanishes exactly when $z=z^*(\zeta)=-B(\zeta)/A(\zeta)$. This is a real M\"obius function of $\zeta$, with $z^*(x_1)=x_1$ and $z^*(x_2)=x_2$, since $K(x_1,x_1)=K(x_2,x_2)=0$; in particular, it is not constant. Its pole, the zero of $A$, lies in $(x_1,x_2)$ by Theorem~\ref{thm:main-classification}. So $z^*$ maps $[x_1,x_2]$ onto $\widehat\R\setminus(x_1,x_2)$, and, since $z^*$ is real, the operator is well-posed exactly when this set misses $(-1,1)$, that is, when $x_1=-1$ and $x_2=1$.

Up to a constant factor, we may take $\alpha+\beta=1$ in \eqref{eq:branch1-solution}; then $\alpha,\beta>0$, and $b=\beta-\alpha$ runs through $(-1,1)$. With $p=-1$ and $q=1$, the kernel is $\alpha(\zeta+1)(z-1)+\beta(\zeta-1)(z+1)=\zeta z+b\zeta-bz-1=(\zeta-b)(z+b)-(1-b^2)$, which gives $\mathcal P_b$; for $b=0$ it is $\zeta z-1$, so $\mathcal P_0=-H_0$. Finally, by Theorem~\ref{thm:main-classification}, $\tau=\alpha/(\alpha+\beta)=(1-b)/2$.
\end{proof}

\begin{theorem}[The group of $\mathcal P_b$]\label{thm:branch1-family}
Let $-1<b<1$ and $\theta_b=\artanh b$. Then
\[
\mathcal P_b(f)(z)=-\frac1{2\sqrt{1-b^2}}\int_\R\sech(r-\theta_b)\,(e^{r\Gamma}f)(z)\,dr
\]
for every $f\in H^\infty(\D)$ (Remark~\ref{rem:selfmaps-coverage}). Here
\[
(e^{r\Gamma}f)(z)=w_r(z)\,f(\psi_r(z)),\qquad\psi_r(z)=\frac{z+\tanh r}{1+z\tanh r},\qquad w_r(z)=\frac{\sech r}{1+z\tanh r},
\]
is the group with generator $\Gamma f=(1-z^2)f'-zf$. The group (its maps, its weight and its generator) is the same for every $b$, and $\mathcal P_b=-(1-b^2)^{-1/2}\,e^{\theta_b\Gamma}H_0$. Thus $b$ only shifts the density: from $-\tfrac12\sech r$ for $\mathcal P_0=-H_0$ to $-\tfrac1{2\sqrt{1-b^2}}\sech(r-\theta_b)$ in general.
\end{theorem}

\begin{proof}
\emph{The group.} Let $\Sigma=\begin{psmallmatrix}0&1\\1&0\end{psmallmatrix}$. Then $e^{r\Sigma}=\begin{psmallmatrix}\cosh r&\sinh r\\\sinh r&\cosh r\end{psmallmatrix}$, so that $e^{r\Gamma}=\Lambda_{e^{r\Sigma}}$. By Lemma~\ref{lem:Lambda}(ii), these operators form a group, and $\partial_re^{r\Gamma}f|_{r=0}=-Q_\Sigma f'-zf=(1-z^2)f'-zf$.

\emph{The formula.} Here $u\equiv-1$ and $v\equiv1$, so $K_u(z)=-(1+b)(z+1)$ and $K_v(z)=(1-b)(z-1)$, and $g=1$. Let $M_b(t)$ be the matrix of $\gamma_t$ with bottom row $D_t$. By Theorem~\ref{thm:main-classification}, the maps $\gamma_t$ have the fixed points $-1$ and $1$, and the eigenvalues of $M_b(t)$ at these points are $D_t(-1)=-2(1-t)(1-b)$ and $D_t(1)=-2t(1+b)$ (Section~\ref{sec:identity}). So, with the projections $E_{-1}=\tfrac12(I-\Sigma)$ and $E_1=\tfrac12(I+\Sigma)$ of the pair $(-1,1)$,
\[
M_b(t)=-2\bigl[(1-t)(1-b)E_{-1}+t(1+b)E_1\bigr],\qquad e^{r\Sigma}=e^{-r}E_{-1}+e^{r}E_1 .
\]
We define $t(r)$ by $t/(1-t)=e^{2(r-\theta_b)}$; then $t$ increases from $0$ to $1$ on $\R$. Since $e^{2\theta_b}=(1+b)/(1-b)$ and $4t(1-t)=\sech^2(r-\theta_b)$, we get
\[
M_b(t(r))=-\sqrt{1-b^2}\,\sech(r-\theta_b)\,e^{r\Sigma},\qquad t'(r)=\tfrac12\sech^2(r-\theta_b).
\]
By Lemma~\ref{lem:average-derivation} and Remark~\ref{rem:selfmaps-coverage}, $\mathcal P_bf=\int_0^1\Lambda_{M_b(t)}f\,dt$ for every $f\in H^\infty(\D)$, and the substitution $t=t(r)$ gives the stated formula. For $b=0$ it reads $\mathcal P_0=-\tfrac12\int_\R\sech r\;e^{r\Gamma}\,dr$, and $\mathcal P_0=-H_0$. So, replacing $r$ by $r+\theta_b$ in the general formula and using the group law, we get $\mathcal P_b=(1-b^2)^{-1/2}e^{\theta_b\Gamma}\mathcal P_0=-(1-b^2)^{-1/2}e^{\theta_b\Gamma}H_0$.
\end{proof}

\begin{proposition}[No resolvent formula in family (I)]\label{prop:branch1-nonresolvent}
For no $b\in(-1,1)$ and no $\mu\in\C$ is $(\mu-\Gamma)\mathcal P_b1$ a constant function. Consequently, no nonzero multiple of $\mathcal P_b$ is a right inverse of $\mu-\Gamma$ on $H^\infty(\D)$; in particular, $\mathcal P_b$ is not a resolvent of $\Gamma$ in the sense of Section~\ref{sec:sg-defs}.
\end{proposition}

\begin{proof}
Integrating directly, $\mathcal P_b1=L_b/\bigl(2(z+b)\bigr)$, where $L_b(z)=\log\frac{(1-b)(1-z)}{(1+b)(1+z)}$. Since $L_b'=-2/(1-z^2)$, it follows that
\[
(\mu-\Gamma)\mathcal P_b1=\frac1{z+b}+\frac{\bigl((\mu+b)z+\mu b+1\bigr)L_b(z)}{2(z+b)^2}.
\]
The coefficient $(\mu+b)z+\mu b+1$ of $L_b$ is not identically zero, since otherwise $\mu=-b$ and $1-b^2=0$. As $L_b$ is not a rational function, neither is $(\mu-\Gamma)\mathcal P_b1$; in particular, it is not constant. If $c\,\mathcal P_b$, $c\ne0$, were a right inverse of $\mu-\Gamma$ on $H^\infty(\D)$, then $(\mu-\Gamma)\mathcal P_b1=1/c$ would be constant. Since a resolvent is a right inverse (Section~\ref{sec:sg-defs}), $\mathcal P_b$ is not a resolvent of $\Gamma$.
\end{proof}

\subsection{\texorpdfstring{The family $\mathcal O_{a,r_2}$}{The family O}}\label{sec:canonical}

\begin{proposition}[The well-posed members of family (II)]\label{prop:canonical-wellposed}
Up to constant factors, the well-posed operators of semigroup type in case \ref{conf:II} are the operators
\[
\mathcal O_{a,r_2}(f)(z)=\frac1{z-a}\int_a^z\frac{f(\zeta)}{r_2-\zeta}\,d\zeta,\qquad -1\le a\le1,\quad r_2\in\R\setminus(-1,1),\quad r_2\ne a .
\]
\end{proposition}

\begin{proof}
By Theorem~\ref{thm:main-classification}, an operator of semigroup type in case \ref{conf:II} has $u\equiv p$, $v=\id$ and $K(\zeta,z)=g(\zeta-q)$. With $g=-1$, $a=p$ and $r_2=q$, it is $\mathcal O_{a,r_2}$, and, conversely, every such kernel gives an operator of semigroup type. The endpoint $u\equiv a$ maps $\D$ into $\overline\D$ exactly when $a\in[-1,1]$. The operator is well-posed exactly when $r_2-\zeta$ does not vanish on the segments $[a,z]$, $z\in\D$, that is, when $r_2\notin(-1,1)$: these segments lie in $\D\cup\{a\}$, and, if $r_2\in(-1,1)$, the segment from $a$ to a point of $\D$ just beyond $r_2$, on the ray from $a$ through $r_2$, contains $r_2$.
\end{proof}

Since $d=1$ in case \ref{conf:II}, we have $m(t)=t$, so $\gamma_s\circ\gamma_t=\gamma_{st}$, and the change of parameter $t=e^{-r}$ turns the maps $\gamma_t$ into a semigroup.

\begin{theorem}[The semigroup of $\mathcal O_{a,r_2}$]\label{thm:canonical-family}
Let $\mathcal O_{a,r_2}$ be as in Proposition~\ref{prop:canonical-wellposed}, let $t=e^{-r}$, let $\gamma_t$ be the maps of $\mathcal O_{a,r_2}$, and let
\[
S_rf=w_r\,(f\circ\gamma_t),\qquad w_r(z)=\frac{r_2-a}{(t-1)z+r_2-at},\qquad r\ge0 .
\]
Then $S_r=\Lambda_{e^{-rE_{r_2}}}$, where $E_a$ and $E_{r_2}$ are the projections of the pair $(a,r_2)$, and $\{S_r\}_{r\ge0}$ is a semigroup with generator $\Gamma_{a,r_2}f=G_{a,r_2}f'+h_{a,r_2}f$, where
\[
G_{a,r_2}(z)=\frac{(z-a)(z-r_2)}{r_2-a},\qquad h_{a,r_2}(z)=\frac{z-a}{r_2-a},
\]
and
\[
\mathcal O_{a,r_2}f=\frac1{r_2-a}\int_0^\infty e^{-r}S_rf\,dr
\]
for every $f\in H^\infty(\D)$.
\end{theorem}

\begin{proof}
\emph{The semigroup.} Here $D_t(z)=(1-t)(r_2-z)+t(r_2-a)$, and the maps $\gamma_t$ have the fixed points $a$ and $r_2$. The matrix of $\gamma_t$ with bottom row $D_t$ has the eigenvalues $D_t(a)=r_2-a$ and $D_t(r_2)=t(r_2-a)$ at these points (Section~\ref{sec:identity}); so, by \eqref{eq:spectral}, it is $(r_2-a)(E_a+tE_{r_2})$, and
\begin{equation}\label{eq:O-matrix}
T_t=\frac1{r_2-a}\,\Lambda_{E_a+tE_{r_2}} .
\end{equation}
For $t=e^{-r}$ we have $w_t=w_r/(r_2-a)$ and $E_a+tE_{r_2}=e^{-rE_{r_2}}$; so $S_r=(r_2-a)\,T_t=\Lambda_{e^{-rE_{r_2}}}$. By Lemma~\ref{lem:Lambda}(ii), with $X=-E_{r_2}$, $\{S_r\}_{r\ge0}$ is a semigroup with generator $Q_{E_{r_2}}f'+h_{a,r_2}f$, because the bottom row of $E_{r_2}$ gives $h_{a,r_2}$; and $Q_{E_{r_2}}=G_{a,r_2}$.

\emph{The integral formula.} By Lemmas~\ref{lem:average-derivation} and~\ref{lem:selfmaps}(ii), \eqref{eq:average} holds for every $f\in H^\infty(\D)$, and the substitution $t=e^{-r}$ in it gives
\[
\mathcal O_{a,r_2}f=\int_0^1w_t\,(f\circ\gamma_t)\,dt=\frac1{r_2-a}\int_0^\infty e^{-r}S_rf\,dr .
\]
\end{proof}

In the normalization of Theorem~\ref{thm:unified}, the group of $\mathcal O_{a,r_2}$ is $U_r=\Lambda_{\Phi_r}$. Since $e^{-rE_{r_2}}=e^{-r/2}\Phi_r$, we have $S_r=e^{r/2}U_r$. This is why the factor $\varrho(r)/g=e^{-r/2}/(r_2-a)$ of Theorem~\ref{thm:unified} (with $g=-1$) becomes $e^{-r}/(r_2-a)$ here.

\begin{proposition}[A resolvent formula in family (II)]\label{prop:canonical-resolvent}
The integral in Theorem~\ref{thm:canonical-family} converges locally uniformly in $\D$. Hence $\mathcal O_{a,r_2}$ is a resolvent of $\Gamma_{a,r_2}$, in the sense of Section~\ref{sec:sg-defs}:
\[
\mathcal O_{a,r_2}f=\frac1{r_2-a}\bigl(1-\Gamma_{a,r_2}\bigr)^{-1}f,\qquad f\in H^\infty(\D).
\]
For $r_2=\infty$, that is, for $K\equiv1$ and the operator $\mathcal O_{a,\infty}$ (which is $\mathcal R_u$ with $u\equiv a$, a member of family (III) with $m_0=0$), we get $G_{a,\infty}(z)=a-z$, $h_{a,\infty}\equiv0$ and $\mathcal O_{a,\infty}=(1-\Gamma_{a,\infty})^{-1}$.
\end{proposition}

\begin{proof}
Since $D_t(z)=(1-t)(r_2-z)+t(r_2-a)$, for $0\le t<1$ the only zero of $D_t$ is $r_2+t(r_2-a)/(1-t)$, which lies beyond $r_2$, on the side away from $a$, hence outside $\D$; and $D_1=r_2-a\ne0$. So $w_r$ is bounded on $[0,\infty)\times Q$ for every compact set $Q\subset\D$, and the integral converges locally uniformly; hence it is $(1-\Gamma_{a,r_2})^{-1}f$, in the sense of Section~\ref{sec:sg-defs}. The case $r_2=\infty$ is Theorem~\ref{thm:branch3} and Proposition~\ref{prop:branch3-factorization} with $\lambda_1=0$.
\end{proof}

\begin{corollary}[A differential equation for the whole family]\label{cor:general-ode}
For finite $r_2$, the function $u=\mathcal O_{a,r_2}f$ satisfies
\begin{equation}\label{eq:general-ode}
(z-a)u'(z)+u(z)=\frac{f(z)}{r_2-z}.
\end{equation}
\end{corollary}

\begin{proof}
By definition, $(z-a)u(z)=\int_a^zf(\zeta)/(r_2-\zeta)\,d\zeta$; differentiating both sides gives \eqref{eq:general-ode}.
\end{proof}

By Section~\ref{sec:classification}, the classical operators $\mathcal C$ and $\mathcal J$ are in family (II) and $\mathcal A$ is in family (III). We specialize Theorem~\ref{thm:canonical-family}, Proposition~\ref{prop:canonical-resolvent} and Corollary~\ref{cor:general-ode} to them.

\begin{corollary}[The classical operators]\label{cor:specializations}
We have $\mathcal C=\mathcal O_{0,1}$, $\mathcal J=\mathcal O_{1,-1}$ and $\mathcal A=\mathcal O_{1,\infty}$. Consequently, with resolvents in the sense of Section~\ref{sec:sg-defs},
\begin{align*}
\Gamma_{\mathcal C}f&=z(z-1)f'+zf, &\mathcal C&=(1-\Gamma_{\mathcal C})^{-1},\\
\Gamma_{\mathcal A}f&=(1-z)f', &\mathcal A&=(1-\Gamma_{\mathcal A})^{-1},\\
\Gamma_{\mathcal J}f&=\tfrac{1-z^2}{2}f'+\tfrac{1-z}{2}f, &\mathcal J&=-\tfrac12(1-\Gamma_{\mathcal J})^{-1},
\end{align*}
and the functions $u=\mathcal Cf$, $u=\mathcal Af$ and $u=\mathcal Jf$ satisfy, respectively,
\begin{align}
z(z-1)u'(z)+(z-1)u(z)&=-f(z),\notag\\
(1-z)u'(z)-u(z)&=-f(z),\notag\\
(1+z)u(z)-(1-z^2)u'(z)&=-f(z).\label{eq:J-ode}
\end{align}
\end{corollary}

\begin{proof}
These identities follow from Table~\ref{tab:examples}. So Theorem~\ref{thm:canonical-family} and Proposition~\ref{prop:canonical-resolvent}, with $(a,r_2)=(0,1)$, $(1,-1)$ and $(1,\infty)$, give the generators and the resolvent formulas; the factor $-\tfrac12$ for $\mathcal J$ is $1/(r_2-a)$. For $\mathcal C$ and $\mathcal J$, the differential equations are \eqref{eq:general-ode}, multiplied by $z-1$ and by $-(1+z)$, respectively; for $\mathcal A$, the equation is $(1-\Gamma_{\mathcal A})u=f$.
\end{proof}

\subsection{\texorpdfstring{The family $\mathcal R_u$}{The family R}}\label{sec:branch3}

\begin{proposition}[The well-posed members of family (III)]\label{prop:branch3-wellposed}
Up to constant factors, the operators of semigroup type in case \ref{conf:III} are the operators $\mathcal R_u$ with
\[
u(z)=x_1+\lambda_1z,\qquad 0\le\lambda_1<1,\quad |x_1|+\lambda_1\le1,
\]
and all of them are well-posed.
\end{proposition}

\begin{proof}
By Theorems~\ref{thm:configurations} and~\ref{thm:main-classification}, the operators of semigroup type in case \ref{conf:III} are the constant multiples of $\mathcal R_u$ with $u(z)=p+m_0(z-p)$, where $p\in\R$ and $m_0\in[0,1)$; that is, with $u(z)=x_1+\lambda_1z$, where $\lambda_1=m_0$ and $p=x_1/(1-\lambda_1)$. The map $u$ sends $\D$ into $\overline\D$ exactly when $|x_1|+\lambda_1\le1$. Since $z-u(z)=(1-\lambda_1)(z-p)$, the substitution $\zeta=p+y(z-p)$, $\lambda_1\le y\le1$, gives
\[
\mathcal R_uf(z)=\frac1{1-\lambda_1}\int_{\lambda_1}^1f\bigl((1-y)p+yz\bigr)\,dy .
\]
Here $|p|\le1$, because $|x_1|\le1-\lambda_1$; so, for $0<y\le1$ and $z\in\D$, the point $(1-y)p+yz$ lies in $\D$. Hence, for $f\in H^\infty(\D)$, the integral is holomorphic in $z\in\D$. Finally, $\mathcal R_u$ is well-posed, since its kernel $K\equiv g$ is a nonzero constant.
\end{proof}

\begin{theorem}[The semigroup of $\mathcal R_u$]\label{thm:branch3}
Let $\mathcal R_u$ be as in Proposition~\ref{prop:branch3-wellposed}, let $p=x_1/(1-\lambda_1)$, and let $r_0=\log(1/\lambda_1)$, with $r_0=\infty$ if $\lambda_1=0$. The maps of $\mathcal R_u$ are $\gamma_t(z)=p+a_1(t)(z-p)$ with $a_1(t)=\lambda_1+t(1-\lambda_1)$. With $t(r)=(e^{-r}-\lambda_1)/(1-\lambda_1)$ they become the maps $\gamma_{t(r)}=\varphi_r$, $\varphi_r(z)=p+e^{-r}(z-p)$, of the semigroup with generator $\Gamma_0f=(p-z)f'$. This holds for $0\le r\le r_0$ if $\lambda_1>0$, and for all $r\ge0$ if $\lambda_1=0$. Moreover,
\[
\mathcal R_uf=\frac1{1-\lambda_1}\int_0^{r_0}e^{-r}\,f\circ\varphi_r\,dr
\]
for every $f\in H^\infty(\D)$.
\end{theorem}

\begin{proof}
Since $K$ is constant, $\gamma_t=(1-t)u+t\,\id$, so $\gamma_t(z)-p=a_1(t)(z-p)$. Then $a_1(t(r))=e^{-r}$ gives $\gamma_{t(r)}=\varphi_r$, and $t(r)\in[0,1]$ exactly when $\lambda_1\le e^{-r}\le1$, that is, for the stated $r$. The dilations $\varphi_r$ about $p$ satisfy $\varphi_r\circ\varphi_s=\varphi_{r+s}$, and $\partial_r\varphi_r|_{r=0}=p-z$ gives the generator $\Gamma_0$. Finally, the substitution $y=e^{-r}$ in the formula for $\mathcal R_uf$ in the proof of Proposition~\ref{prop:branch3-wellposed} gives the stated integral, since $(1-y)p+yz=\varphi_r(z)$.
\end{proof}

If $0<\lambda_1<1$, the integral in Theorem~\ref{thm:branch3} is cut off at $r_0$. The next proposition expresses this cut-off through the composition operator $C_uf=f\circ u$, and decides when $\mathcal R_u$ is a resolvent.

\begin{proposition}[A resolvent formula in family (III)]\label{prop:branch3-factorization}
In the setting of Theorem~\ref{thm:branch3}, let $C_uf=f\circ u$ and $(1-\Gamma_0)^{-1}f=\int_0^\infty e^{-r}f\circ\varphi_r\,dr$. Then
\[
\mathcal R_uf=\frac1{1-\lambda_1}\,(1-\Gamma_0)^{-1}(1-\lambda_1C_u)f
\]
for every $f\in H^\infty(\D)$. Moreover, $\mathcal R_u$ is a resolvent of $\Gamma_0$, in the sense of Section~\ref{sec:sg-defs}, if and only if $\lambda_1=0$. Then $\mathcal R_u=(1-\Gamma_0)^{-1}=\mathcal O_{x_1,\infty}$; in particular, the adjoint Ces\`aro operator $\mathcal A=\mathcal O_{1,\infty}$ is in family (III).
\end{proposition}

\begin{proof}
\emph{The factorization.} For $h\in H^\infty(\D)$, the integral $(1-\Gamma_0)^{-1}h=\int_0^\infty e^{-r}h\circ\varphi_r\,dr$ converges locally uniformly, since $h$ is bounded. If $\lambda_1=0$, the factorization is the formula of Theorem~\ref{thm:branch3}. If $\lambda_1>0$, then $u=\varphi_{r_0}$, so $\lambda_1C_uf=e^{-r_0}f\circ\varphi_{r_0}$; since $\varphi_{r_0}\circ\varphi_r=\varphi_{r+r_0}$, the operator $(1-\Gamma_0)^{-1}\lambda_1C_u$ gives the tail of the Laplace integral beyond $r_0$:
\[
(1-\Gamma_0)^{-1}(\lambda_1C_uf)=\int_0^\infty e^{-(r+r_0)}f\circ\varphi_{r+r_0}\,dr=\int_{r_0}^\infty e^{-r}f\circ\varphi_r\,dr .
\]
Subtracting it from $(1-\Gamma_0)^{-1}f$ leaves $\int_0^{r_0}e^{-r}f\circ\varphi_r\,dr$, which is $(1-\lambda_1)\mathcal R_uf$ by Theorem~\ref{thm:branch3}.

\emph{When $\mathcal R_u$ is a resolvent.} If $\lambda_1=0$, then $u\equiv x_1=p$, and the factorization reads $\mathcal R_u=(1-\Gamma_0)^{-1}$; this operator is $\mathcal O_{x_1,\infty}$. Conversely, let $\mathcal R_u=c\,(\mu-\Gamma_0)^{-1}$ for some constants $\mu$ and $c\ne0$. For $e_n(z)=(z-p)^n$ we have $(\mu-\Gamma_0)^{-1}e_n=e_n/(\mu+n)$, where $\operatorname{Re}\mu>0$, since the integral converges for $e_0=1$, and $C_ue_n=\lambda_1^ne_n$; so the factorization gives
\[
\mathcal R_ue_n=\frac{1-\lambda_1^{n+1}}{1-\lambda_1}\,\frac{e_n}{n+1}.
\]
Comparing with $c\,e_n/(\mu+n)$, the cases $n=0$ and $n=1$ give $c=\mu$ and $(1+\lambda_1)/2=\mu/(\mu+1)$, that is, $\mu=(1+\lambda_1)/(1-\lambda_1)$. Then the case $n=2$ gives $(1+\lambda_1+\lambda_1^2)/3=(1+\lambda_1)/(3-\lambda_1)$, that is, $\lambda_1(1-\lambda_1)^2=0$; so $\lambda_1=0$.
\end{proof}

\subsection{Comparison of the three families}\label{sec:comparison}
Table~\ref{tab:comparison} compares the three families. All of them are integrals of a group of weighted composition operators (Theorem~\ref{thm:unified}), and they differ in the interval $\Omega$, which reflects their endpoints (Section~\ref{sec:lift}). The resolvents among them are exactly the operators with $\Omega=(0,\infty)$, in accordance with the definition of a resolvent as a Laplace integral over $(0,\infty)$ (Section~\ref{sec:sg-defs}).

\begin{table}[ht]
\footnotesize
\setlength{\tabcolsep}{4pt}
\begin{tabular}{@{}lllll@{}}
\toprule
Family & Endpoints & $\Omega$ & Generator & Resolvent of the generator\\
\midrule
$\mathcal P_b$ & $u\equiv-1$, $v\equiv1$ & $\R$ & $(1-z^2)f'-zf$ & never (Proposition~\ref{prop:branch1-nonresolvent})\\[4pt]
$\mathcal O_{a,r_2}$ & $u\equiv a$, $v=\id$ & $(0,\infty)$ & $\dfrac{(z-a)\bigl((z-r_2)f'+f\bigr)}{r_2-a}$ & always (Proposition~\ref{prop:canonical-resolvent})\\[8pt]
$\mathcal R_u$ & $u(z)=x_1+\lambda_1z$, $v=\id$ & $(0,\log(1/\lambda_1))$ & $(p-z)f'$ & exactly when $\lambda_1=0$ (Proposition~\ref{prop:branch3-factorization})\\
\bottomrule
\end{tabular}
\caption{The three families of well-posed operators of semigroup type: endpoints, interval $\Omega$ of Theorem~\ref{thm:unified}, and generator of Theorems~\ref{thm:branch1-family}, \ref{thm:canonical-family} and~\ref{thm:branch3}; here $\log(1/\lambda_1)=\infty$ if $\lambda_1=0$.}
\label{tab:comparison}
\end{table}

\begin{remark}[The well-posed operators are averages of self-maps]\label{rem:selfmaps-coverage}
By Propositions~\ref{prop:branch1-wellposed}, \ref{prop:canonical-wellposed} and~\ref{prop:branch3-wellposed}, every well-posed operator of semigroup type is in one of the cases of Lemma~\ref{lem:selfmaps}: family (I) with $p=-1$ and $q=1$; family (II) with $q\notin(-1,1)$; and family (III). Hence every $\gamma_t$, $0<t<1$, maps $\D$ into $\D$. The other hypotheses of Lemma~\ref{lem:average-derivation} hold at every $z\in\D$ with $u(z)\ne v(z)$. Indeed, $K_v=g\widehat D_0$ and $K_u=g\widehat D_1$ do not vanish in $\D$, because $g$ is a nonzero constant and $\widehat D_0$, $\widehat D_1$ have no zero in $\D$, by \eqref{eq:Dhat}. So Lemma~\ref{lem:average-derivation}, and with it the formulas of Theorems~\ref{thm:unified} and~\ref{thm:branch1-family}, applies to every $f\in H^\infty(\D)$ at every such $z$, and at the remaining point $z=p$ by continuity.
\end{remark}

\begin{remark}[Operators with the same fixed points]\label{rem:same-group}
By Theorem~\ref{thm:unified}, operators of semigroup type with the same fixed points are averages of the same group, up to the direction of $r$, over different intervals $\Omega$. Among the well-posed operators of different families, this happens only for the fixed points $\pm1$, that is, for $\mathcal P_b$, $\mathcal J=\mathcal O_{1,-1}$ and $\mathcal O_{-1,1}$. Since $E_{-1}=\tfrac12(I-\Sigma)$ and $E_1=\tfrac12(I+\Sigma)$, with $\Sigma$ as in the proof of Theorem~\ref{thm:branch1-family}, the semigroup of Theorem~\ref{thm:canonical-family} is $S_r=\Lambda_{e^{-rE_{-1}}}=e^{r/2}e^{(r/2)\Gamma}$ for $\mathcal J$, and $S_r=\Lambda_{e^{-rE_1}}=e^{r/2}e^{-(r/2)\Gamma}$ for $\mathcal O_{-1,1}$. So, with the group $\{e^{r\Gamma}\}$ of $H_0$,
\[
H_0=\frac12\int_\R\sech r\;e^{r\Gamma}\,dr,\qquad \mathcal J=-\int_0^\infty e^{-r}e^{r\Gamma}\,dr,\qquad \mathcal O_{-1,1}=\int_0^\infty e^{-r}e^{-r\Gamma}\,dr .
\]
That is, in the sense of Section~\ref{sec:sg-defs}, $\mathcal J=-(1-\Gamma)^{-1}$ and $\mathcal O_{-1,1}=(1+\Gamma)^{-1}$, the latter for the semigroup $\{e^{-r\Gamma}\}_{r\ge0}$, with generator $-\Gamma$.
\end{remark}

\subsection{\texorpdfstring{The operators $\mathcal O_{a,r_2}$ up to M\"obius changes of variable}{The operators O up to changes of variable}}\label{sec:covariance}
The operator $\mathcal O_{a,r_2}$ is determined by the fixed points $a$ and $r_2$ of its maps, and it transforms naturally under the real M\"obius maps of $\D$ onto itself. We write $\widehat{\mathcal O}_{a,r_2}=(r_2-a)\,\mathcal O_{a,r_2}$ and $\widehat{\mathcal O}_{a,\infty}=\mathcal O_{a,\infty}$; by Proposition~\ref{prop:canonical-resolvent}, $\widehat{\mathcal O}_{a,r_2}=(1-\Gamma_{a,r_2})^{-1}$. For a M\"obius map $\varphi=\gamma_S$, where $S$ is a real invertible matrix with bottom row $(c,d)$, we write $\Lambda_\varphi=\Lambda_S$, that is,
\[
\Lambda_\varphi f(z)=\frac{1}{cz+d}\cdot f(\varphi(z)),
\]
which is $(\varphi')^{1/2}(f\circ\varphi)$, up to a constant factor. The matrix $S$, and hence $\Lambda_\varphi$, is determined up to a constant factor, which does not affect what follows.

\begin{lemma}[M\"obius covariance]\label{lem:covariance}
Let $\varphi$ be a real M\"obius map of $\D$ onto itself, and let $\mathcal O_{a,r_2}$ be well-posed, with $r_2$ finite or $r_2=\infty$. Then $\mathcal O_{\varphi(a),\varphi(r_2)}$ is well-posed, and, for every $f\in H^\infty(\D)$,
\[
\widehat{\mathcal O}_{a,r_2}(\Lambda_\varphi f)=\Lambda_\varphi\bigl(\widehat{\mathcal O}_{\varphi(a),\varphi(r_2)}f\bigr).
\]
\end{lemma}

\begin{proof}
Since $\varphi$ is real and maps $\D$ onto itself, it maps $[-1,1]$ onto itself and $\widehat\R\setminus(-1,1)$ onto itself; so $\mathcal O_{\varphi(a),\varphi(r_2)}$ is well-posed, by Proposition~\ref{prop:canonical-wellposed}. Let $a'=\varphi(a)$ and $r'=\varphi(r_2)$, let $E_a$ and $E_{r_2}$ be the projections of the pair $(a,r_2)$, and let $E'_{a'}$ and $E'_{r'}$ be those of the pair $(a',r')$. By \eqref{eq:O-matrix}, and by the definition of $\mathcal O_{a,\infty}$ if $r_2=\infty$,
\[
\widehat{\mathcal O}_{a,r_2}f=\int_0^1\Lambda_{E_a+tE_{r_2}}f\,dt ,
\]
and similarly for $\widehat{\mathcal O}_{a',r'}$. The matrix $S$ of $\varphi$ maps the vectors of $a$ and $r_2$ to multiples of the vectors of $a'$ and $r'$. Hence $E'_{a'}S=SE_a$ and $E'_{r'}S=SE_{r_2}$, since both sides act in the same way on the vectors of $a$ and $r_2$. So, by Lemma~\ref{lem:Lambda}(i), for $0<t\le1$,
\[
\Lambda_S\bigl(\Lambda_{E'_{a'}+tE'_{r'}}f\bigr)=\Lambda_{(E'_{a'}+tE'_{r'})S}f=\Lambda_{S(E_a+tE_{r_2})}f=\Lambda_{E_a+tE_{r_2}}\bigl(\Lambda_Sf\bigr).
\]
Integrating over $t$ gives $\Lambda_\varphi\bigl(\widehat{\mathcal O}_{a',r'}f\bigr)=\widehat{\mathcal O}_{a,r_2}(\Lambda_\varphi f)$.
\end{proof}

Since $1/(cz+d)$ is bounded and bounded away from $0$ on $\D$, the operator $\Lambda_\varphi$ maps $H^\infty(\D)$ onto itself, with inverse $\Lambda_{\varphi^{-1}}$, up to a constant factor. So Lemma~\ref{lem:covariance} says that $\widehat{\mathcal O}_{a,r_2}=\Lambda_\varphi\,\widehat{\mathcal O}_{\varphi(a),\varphi(r_2)}\,\Lambda_\varphi^{-1}$. We call two operators \emph{equivalent} if one of them is, in this way, similar to a constant multiple of the other; since the operators $\Lambda_\varphi$ form a group, up to constant factors, this is an equivalence relation. Since $\varphi$ maps $(-1,1)$, $\{-1,1\}$ and $\widehat\R\setminus[-1,1]$ onto themselves, it preserves the position of $a$ and $r_2$ relative to the unit circle.

\begin{corollary}[The classes of the operators $\mathcal O_{a,r_2}$]\label{cor:covariance-classes}
Every well-posed operator $\mathcal O_{a,r_2}$, including the operators $\mathcal O_{a,\infty}$, is equivalent to one of the following:
\begin{enumerate}[label=\textup{(\roman*)}]
\item $\mathcal C$, if $-1<a<1$ and $r_2=\pm1$;
\item $\mathcal A$, if $a=\pm1$ and $|r_2|>1$, including $r_2=\infty$;
\item $\mathcal J$, if $a=\pm1$ and $r_2=-a$;
\item $\mathcal O_{0,r}$, with $r>1$ or $r=\infty$, if $-1<a<1$ and $|r_2|>1$, including $r_2=\infty$.
\end{enumerate}
\end{corollary}

\begin{proof}
By Lemma~\ref{lem:covariance}, $\mathcal O_{a,r_2}$ is equivalent to $\widehat{\mathcal O}_{\varphi(a),\varphi(r_2)}$. With $\varphi(w)=-w$, we may change the signs of $a$ and $r_2$. In (i) and (iv), the map $\varphi(w)=(w-a)/(1-aw)$ sends $a$ to $0$, fixes $\pm1$, and maps $\widehat\R\setminus[-1,1]$ onto itself; this gives $\widehat{\mathcal O}_{0,1}=\mathcal C$ in (i), and $\widehat{\mathcal O}_{0,r}$ with $|r|>1$ or $r=\infty$ in (iv). In (ii), with $a=1$, the map $\varphi(w)=(r_2w-1)/(r_2-w)$, or $\varphi=\id$ if $r_2=\infty$, fixes $1$ and sends $r_2$ to $\infty$; this gives $\widehat{\mathcal O}_{1,\infty}=\mathcal A$. In (iii), $\widehat{\mathcal O}_{1,-1}=-2\mathcal J$.
\end{proof}

So, up to constant factors and real M\"obius changes of variable, the classical operators $\mathcal C$, $\mathcal A$ and $\mathcal J$ represent the classes in which $a$ or $r_2$ lies on the unit circle, and the remaining operators form a one-parameter family of classes. The equivalence does not respect the families of Theorem~\ref{thm:main-classification}: for instance, $\mathcal O_{1,3}$, of family \ref{conf:II}, is equivalent to $\mathcal A$, of family \ref{conf:III}.

\section{Concluding remarks and open problems}\label{sec:conclusion}
We have not studied these operators as bounded operators on Banach spaces of holomorphic functions, such as the Hardy spaces $H^p$ and the Bergman spaces, for which norm estimates are given in \cite{Diamantopoulos2010}. The semigroup formulas obtained here are a natural starting point for norm and spectral estimates on these spaces, in the spirit of \cite{Siskakis1987,Siskakis1996}; the family $\mathcal O_{a,r_2}$, for instance, contains the generalized Ces\`aro operators $r\,\mathcal O_{0,r}f(z)=\frac1z\int_0^zf(\zeta)\,(1-\zeta/r)^{-1}\,d\zeta$, $r>1$, studied in \cite{AlbaneseBonetRicker2025,AlbaneseBonetRickerCM2025}. Two further questions remain open.

\emph{Other changes of variable.} Our results use the change of variable of Lemma~\ref{lem:average-derivation}, which is M\"obius in $t$, and the assumption (C4) that $\gamma_t$ is M\"obius in $z$. For a semigroup $\{\psi_r\}$ of nonconstant rational maps of constant degree $d$, the relation $\psi_{2r}=\psi_r\circ\psi_r$ gives $d=d^2$, so $d=1$; this suggests that (C4) is not merely technical, although exceptional drops of the degree, and the relation with the parameter $t$, need a separate argument. It remains open whether a change of variable in \eqref{eq:I} that is not M\"obius in $t$ can produce a semigroup outside the criteria and the classification obtained here.

\emph{Operators with nonconstant $g$.} If the maps $\gamma_t$ contain the identity but $g$ is not constant, the maps form a semigroup but the operators $T_t$ do not. Then \eqref{eq:kernel-interp} gives further families of kernels, and the computation in the proof of Theorem~\ref{thm:unified} writes these operators as $1/g$ times an integral of a group of weighted composition operators. Which of them are defined on bounded functions, and whether estimates for the semigroup can be transferred to them, is not addressed here.

\section*{Declaration on the use of generative AI}
The author used generative AI tools based on large language models, in particular Claude (Anthropic), in the research and in the preparation of this article: to explore and develop arguments and computations, to check proofs and computations, also numerically and symbolically, to draft and edit parts of the text, and to write the Lean code of the companion \cite{LeanCompanion}. The author has reviewed and verified all the results, proofs and text, and the algebraic computations listed in Section~\ref{sec:intro} have also been checked in Lean. The author takes full responsibility for the content of the article.

\end{document}